\documentclass[11pt]{amsart}
\usepackage{amsfonts,amsmath,amssymb,amsthm}
\usepackage[margin=2.7cm,top=2.55cm,bottom=2.55cm,marginparwidth=2.3cm]{geometry}
\usepackage[backend=biber,style=alphabetic,sorting=anyt,
  maxbibnames=99,giveninits=true,isbn=false,url=false,doi=false]{biblatex}
\newbibmacro{linktitle}[1]{%
  \iffieldundef{doi}
    {\iffieldundef{eprint}
      {\iffieldundef{url}{#1}{\href{\thefield{url}}{#1}}}
      {\href{https://arxiv.org/abs/\thefield{eprint}}{#1}}}
    {\href{https://doi.org/\thefield{doi}}{#1}}}
\DeclareFieldFormat*{title}{\usebibmacro{linktitle}{\mkbibemph{#1}}}
\DeclareFieldFormat[article]{volume}{\mkbibbold{#1}}
\DeclareFieldFormat{pages}{#1}
\renewbibmacro{in:}{\ifentrytype{article}{}{\printtext{\bibstring{in}\intitlepunct}}}
\appto{\bibsetup}{\emergencystretch=1em}
\usepackage{graphicx}
\usepackage{comment}
\usepackage{tikz}
\usetikzlibrary{decorations.pathreplacing}
\usepackage{hyperref}
\newcommand\Cvar{C_{\mathrm{var}}}\newcommand\Cmem{C_{\mathrm{mem}}}\newcommand\Cerr{C_{\mathrm{err}}}\newcommand\R{\mathbb R}
\newcommand\dist{\mathrm{dist}}
\newcommand\Det{\mathrm{Det}}
\newcommand\cof{\mathrm{cof}}
\newcommand\Var{\mathrm{Var}}
\newcommand\dd{\mathrm{d}}
\newcommand\dx{\,\dd x}
\newcommand\dy{\,\dd y}
\newcommand\dz{\,\dd z}
\newcommand\dr{\,\dd r}

\newcommand\dt{\,\dd t}

\newcommand\dtheta{\,\dd\theta}
\newcommand\drho{\,\dd\rho}

\newcommand\Varw{\Var^{\omega}}
\newcommand\VarB{\Var^{B}}
\newcommand\supp{\mathrm{supp\,}}
\newcommand\calH{\mathcal H}
\newcommand\curl{\mathrm{curl}\,}
\newcommand\II{\mathrm{II}}\newcommand\Eplate{E}\newcommand\EFvK{E^{\rm FvK}}
\newcommand\Ethreed{E^{\rm 3d}}
\newcommand\proofstep[1]{\ifvmode\addvspace{\smallskipamount}\fi#1}\usepackage{enumitem}
\setlist[itemize]{label=\tiny$\bullet$}
\newcommand\kFvK{\kappa_{\rm FvK}}
\def\Xint#1{\mathchoice
 {\XXint\displaystyle\textstyle{#1}}%
 {\XXint\textstyle\scriptstyle{#1}}%
 {\XXint\scriptstyle\scriptscriptstyle{#1}}%
 {\XXint\scriptscriptstyle\scriptscriptstyle{#1}}%
 \!\int}
\def\XXint#1#2#3{{\setbox0=\hbox{$#1{#2#3}{\int}$ }
 \vcenter{\hbox{$#2#3$ }}\kern-.6\wd0}}
\def\fint{\Xint-}
\newtheorem{theorem}{Theorem}[section]
\newtheorem{proposition}[theorem]{Proposition}
\newtheorem{lemma}[theorem]{Lemma}
\newtheorem{corollary}[theorem]{Corollary}
\theoremstyle{remark}
\newtheorem{remark}[theorem]{Remark}
\numberwithin{equation}{section}
\title[Clamped conical sheets]{A logarithmic lower bound for clamped conical sheets}
\author{Sergio Conti and Patrick Dondl}
\makeatletter
\def\@setauthors{\medskip
  \begin{center}\normalfont
  {\scshape Sergio Conti$^{1}$ and Patrick Dondl$^{2}$}\\[3mm]
  {\footnotesize\itshape
  $^1$\,Institut f\"ur Angewandte Mathematik, Universit\"at Bonn, 53115 Bonn, Germany\\[1mm]
  $^2$\,Fakult\"at f\"ur Mathematik und Physik, Universit\"at Freiburg, 79104 Freiburg, Germany\\}
  \end{center}}
\makeatother

\date{December 21, 2026}
\subjclass[2020]{74K20, 74B20,  49J45, 74G65}
\keywords{Thin elastic sheets, d-cones, energy scaling laws, nonlinear plate theory, F\"oppl--von K\'arm\'an theory, Gaussian curvature}
\begin{document}

\begin{abstract}
We consider a thin elastic disk clamped along its boundary to an exact non-planar cone: its position and gradient are prescribed on the boundary. We prove that the geometrically nonlinear energy for a plate of thickness $h$
is at least $c\,h^2\log\frac1h$.
The same holds for three-dimensional elasticity, with Dirichlet boundary data on the full lateral boundary, and for clamped competitors within the F\"oppl--von K\'arm\'an model.
This proves the clamped case of a conjecture by Brandman, Kohn and Nguyen (2013) and a conjecture by Olbermann (2019).
The lower bound is equivalent to an inequality which does not involve $h$: the bending energy of a competitor is at least $\frac1C\log\frac1M-C$, where $M$ is the $L^2$ norm of its strain.
The proof uses a weighted degree of the Gauss map, computed on {a circle around the sheet} (a ``lobe functional''), to show that every mollification of a competitor on a dyadic scale between $M^{1/2}$ and $1$ {carries Gaussian curvature of order one, of which the strain accounts only for a small part. The rest is created by the mollification, and what the mollifications create on all scales together is bounded by the bending energy.}
This work was carried out with the assistance of the AI models Claude Opus 5.5 and Fable 5.2. The main results have been formally verified in Lean~4.
\end{abstract}

\maketitle

\section{Introduction}\label{sec:intro}

Developable cones, or d-cones, are conical isometric immersions of the plane into $\R^3$. They provide a prominent example of energy-driven pattern formation \cite{KohnICM}
and describe the shape seen in the following experiment.
Consider pushing a thin circular sheet at its centre into a hollow cylinder of smaller radius. Away from a small core around the tip, the sheet takes the shape of a cone made of straight lines through the tip, and it is nearly unstretched \cite{BenAmarPomeau,CerdaMahadevan98}. The sheet rests on the rim of the cylinder along an arc and lifts off over a sector, whose opening angle does not depend on how far the sheet is pushed \cite{CerdaMahadevan98,ChaiebMeloGeminard}. A d-cone is the idealized, completely unstretched version of this shape.

Mathematically, the problem was first
addressed by Brandman, Kohn and Nguyen \cite{BKN}. We start by summarizing the setting. A
d-cone with apex at the origin
is the map
\begin{equation*}
u_c:\R^2\to\R^3, \qquad
 u_c(\rho\cos\theta,\rho\sin\theta)=\rho\,\Gamma(\theta)
 ,
\end{equation*}
where $\Gamma$ is a closed curve on the unit sphere of length $2\pi$, parametrized by arc length. Away from the origin $Du_c\in O(2,3)$, the set of linear isometries from $\R^2$ to $\R^3$, and $|D^2u_c|=|\kappa_g(\theta)|/\rho$, with $\kappa_g$ the geodesic curvature of $\Gamma$. The d-cone is planar if and only if $\Gamma$ is a great circle. In the experiment, $\Gamma$ is determined by a one-dimensional obstacle problem \cite{CerdaMahadevan05}, studied analytically and numerically in \cite{Olbermann1D,FigalliMooney,Bartels}.

We call a deformation $u:B_1\to\R^3$ of the disk a \emph{competitor} if it is clamped to the d-cone, i.e.
\begin{equation}\label{eq:introbc}
 u=u_c\quad\text{and}\quad Du=Du_c\qquad\text{on }\partial B_1 .
\end{equation}
We work in the framework of geometrically nonlinear plate theory: for a (scaled) thickness $h>0$ the energy of a competitor is
\begin{equation}\label{eq:introE}
 \Eplate_h(u)=\int_{B_1}\dist^2(Du,O(2,3))+h^2|D^2u|^2\dx ,
\end{equation}
where the first term, the membrane term, measures stretching and the second measures bending. \emph{The question is how the minimal energy among all competitors scales with $h$.}

An upper bound can be found by an elementary computation starting with the d-cone itself. Since $Du_c\in O(2,3)$, the membrane term vanishes for $u_c$, but its bending energy diverges at the apex. On the annulus $B_1\setminus B_r$ it is
\begin{equation*}
 h^2\int_r^1\int_0^{2\pi}\frac{\kappa_g^2(\theta)}{\rho^2}\,\rho\dtheta\drho=\|\kappa_g\|_{L^2((0,2\pi))}^2\,h^2\log\frac1r .
\end{equation*}
Smoothing the d-cone on a disk of radius $r$ around the apex costs of order $r^2$ in stretching and of order $h^2$ in bending, and the choice $r\sim h$ yields a competitor with energy $\|\kappa_g\|^2_{L^2((0,2\pi))}h^2\log\frac1h+O(h^2)$ (Proposition~\ref{prop:upper}), which is essentially the argument used in the physics literature \cite{BenAmarPomeau,CerdaMahadevan98,Witten07}.
For a more detailed discussion of the core region, which in experiments exhibits a crescent-shaped singularity, we refer to \cite{ChaiebMelo,LiangWitten,WangWitten}.

We prove that this scaling is optimal. No competitor has an energy substantially smaller than that of the smoothed cone. Precisely, we show that for any $\Gamma$ which is not a great circle there is $c=c(\Gamma)>0$ such that
\begin{equation*}
 \Eplate_h(u)\ge c\,h^2\log\frac1h
\end{equation*}
for all $h\in(0,1]$ and all $u\in W^{2,2}(B_1;\R^3)$ with $u=u_c$ and $Du=Du_c$ on $\partial B_1$ (Theorem~\ref{thm:nl}). Together with the upper bound this determines the scaling of the minimal energy.
{The lower bound is obtained from an estimate which bounds the bending of a competitor from below in terms of its stretching: there is $c=c(\Gamma)>0$ such that
\begin{equation*}
 \int_{B_1}|D^2u|^2\dx\ge c\log\frac1{\|\dist(Du,O(2,3))\|_{L^2(B_1)}}-\frac1c
\end{equation*}
for all competitors (Theorem~\ref{thm:interp}).} As a consequence we obtain a corresponding lower bound for three-dimensional nonlinear elasticity, with clamping replaced by Dirichlet data on the lateral boundary of the cylinder $B_1\times(-\frac h2,\frac h2)$ (Theorem~\ref{thm:3d}).
The two functionals are connected through the rigidity estimate of Friesecke, James and M\"uller \cite{FJM02}.
We also obtain the same bounds for the F\"oppl--von K\'arm\'an energy, using a simplified version of the same proof ({Theorems~\ref{thm:fvk} and~\ref{thm:fvkinterp}}). This last case contains all central ideas in their simplest form, and we use it in Section~\ref{subsectionsketch} to illustrate the proof.
These results have been formally verified in Lean~4 (Section~\ref{sec:lean}).

This paper contributes to the broader programme of deriving ansatz-free energy scaling laws for thin elastic sheets \cite{KohnICM}, see \cite{MullerLN,LewickaBook,LewickaMahadevan} for surveys. The plate and F\"oppl--von K\'arm\'an energies used here are justified as limits of three-dimensional elasticity \cite{Ciarlet80,FJM02,FJM06}. Ansatz-free scaling laws are known, for example, for compressed films \cite{BCDM00,BCDM02,BourneContiMueller2017},
for annular films under tension \cite{BellaKohnCPAM},
for wrinkling induced by a non-Euclidean metric under additional hypotheses on the deformation \cite{BellaKohn2014},
for indented cones \cite{COT}, for axially
  compressed cylinders \cite{TobascoCylinder},
and for curved shells stamped flat, where the energy is known to leading order \cite{Tobasco2021}.
Crumpled sheets are characterized by ridges, whose
 energy
 is expected to scale as $h^{5/3}$ \cite{LGLMW,Witten07}. For a model of the minimal ridge with Dirichlet boundary conditions, a lower bound was proved in the F\"oppl--von K\'arm\'an setting in \cite{Venkataramani}. The nonlinear version of that lower bound and a general $h^{5/3}$ upper bound were obtained in \cite{ContiMaggi},
 see \cite{vizzari2026energyscalingvonkarman} for the F\"oppl--von K\'arm\'an setting, but the lower bound for the general crumpling problem remains open.

The d-cone problem was first analyzed by Brandman, Kohn and Nguyen \cite{BKN}, who proved the logarithmic lower bound for a sheet which coincides with the d-cone on $\partial B_1$ and whose centre is held (nearly) fixed. M\"uller and Olbermann \cite{MullerOlbermann} {determined the minimal energy up to a term of order $h^2\log\log\frac1h$, with the optimal prefactor.}
Brandman, Kohn and Nguyen conjectured that the scaling persists without any constraint at the centre \cite[Section~1.1]{BKN}, and Theorem~\ref{thm:nl} proves exactly this for clamped boundary data. For the physical setting of a sheet pushed into a hollow cylinder no lower bound beyond $h^{-2}\min\Eplate_h\to\infty$ is known \cite[Section~5.1]{MullerLN}. Olbermann \cite{OlbermannBVP} introduced the clamped problem \eqref{eq:introbc}, and proved matching bounds of order $h^{p/(p-1)}$ for the F\"oppl--von K\'arm\'an energy with the bending term measured in $L^p$, $p\in(2,\frac83)$. For $p=2$ he conjectured the scaling $h^2\log\frac1h$ \cite[Remark~2.2(iii)]{OlbermannBVP}, which Theorem~\ref{thm:fvk} proves. Gladbach and Olbermann \cite{GladbachOlbermann} proved the logarithmic lower bound for a sector clamped to a regular cone, under the assumption that the out-of-plane displacement is convex. Convexity is also assumed in their recent analysis of ridges connecting disclinations \cite{GladbachOlbermannRidges}.  {The statements and the methods of \cite{MullerOlbermann,OlbermannBVP,GladbachOlbermann} are compared with ours in Section~\ref{sec:context}.}

A conical singularity of a different nature is the disclination, in which a sector is removed from the sheet, or added to it, and the edges are glued together. Here the reference metric is itself singular at the tip, the energy again scales as $h^2\log\frac1h$, and the lower bounds come from intrinsic geometry, for example from the Gaussian curvature concentrated at the tip or from a Burgers vector \cite{OlbermannRegular,OlbermannDisclination,OlbermannShape,MullerOlbermannSIAM,KMPDefects}. In this spirit, Kupferman, Maor and Padilla-Garza \cite{KMPWillmore} bound the bending energy of an isometric immersion from below by an $H^{-1}$-norm of the Gaussian curvature, including the curvature enclosed by holes, and by the Burgers vectors of closed curves; see also \cite{MaorShachar,KupfermanMaorShachar} on the role of curvature in non-Euclidean elasticity. For the d-cone the reference metric is flat, and all
these quantities vanish, also on an annulus around the apex.
The singularity is purely extrinsic, and it is forced by the boundary data, not by the metric.

In the limit $h\to0$ the energy $h^{-2}E_h$ reduces to the bending energy of isometric immersions of class $W^{2,2}$ \cite{FJM02,FJM06}, which are developable and can be approximated by smooth isometric immersions
 \cite{Kirchheim,Pakzad04,HornungApprox,JerrardPakzad}.
  The d-cone
is an isometric immersion of the disk which is not of class $W^{2,2}$. Below this regularity, isometric immersions are flexible,
so a
lower bound has to use the bending term in an essential way.

Our results leave many open questions. 
The conjecture of \cite{BKN} for the case where only $u=u_c$ is prescribed on $\partial B_1$ remains open. Furthermore, 
we do not determine the prefactor. The natural conjecture is that the minimal energy is $\|\kappa_g\|_{L^2((0,2\pi))}^2h^2\log\frac1h\,(1+o(1))$, as in the upper bound (Proposition~\ref{prop:upper}).
We do not obtain any information on the shape of low-energy competitors, for example whether they are close to a cone, or where their apex is. Indeed,
{the boundary data enter our argument only through a line integral on a circle around the sheet, and the sheet itself only through global quantities: the $L^2$ norms of the strain and of $D^2u$, and the $L^1$ norm of the Gaussian curvature created by mollification, wherever it sits. The argument therefore
does not locate the apex. It does not apply to a sector clamped only on its curved boundary, as in
\cite{GladbachOlbermann}: there the circle would meet the free straight edges, where Stokes' theorem produces boundary terms which are not controlled.} On the positive side it can be applied to
a disk with a hole, $B_1\setminus\overline B_R(x_0)$. It yields the natural bound $c\,h^2\log\frac1R$ for $R\ge h$, with $c$ independent of the position $x_0$ of the hole as long as $B_{2R}(x_0)\subset B_1$ (Corollary~\ref{cor:annulus}). {The hole only removes the mollification scales below its radius.}

Our proof rests on a weighted degree of the Gauss map, the \emph{lobe functional}, which extends the weighted degree of $\nabla u$ introduced in the F\"oppl--von K\'arm\'an setting
by Olbermann \cite{OlbermannBVP}.
A d-cone is developable away from the origin, and in a distributional sense its total Gaussian curvature vanishes also at its apex. In the language of electrostatics, with the Gaussian curvature as charge density, the apex is neutral. But it is neutral in the way a multipole is. The loop of normals of the d-cone
encloses regions of opposite winding, its \emph{lobes}
(Figure~\ref{fig:dcone},
Lemma~\ref{lemma:nonneutral}).
Every smooth surface with the same boundary data carries a net positive Gaussian curvature where its normal lies in one lobe and a net negative one where it lies in another, and only their sum vanishes. A weight which depends on the normal tells the lobes apart.
The lobe functional is a line integral over a circle around the sheet. It is fixed by the boundary data, and for a suitable weight it is of order one.
By Stokes' theorem, the lobe functional of a smooth map is the Gaussian curvature inside the circle, weighted by a function of the normal. This fails for the d-cone, whose Gauss map is discontinuous at the apex, but it holds for every smooth competitor. Hence every mollified competitor carries a weighted Gaussian curvature of order one.
The Gaussian curvature of the competitor itself is controlled by the membrane term in a negative Sobolev norm, and this control survives a mollification on the scale $\varepsilon$ as long as $\varepsilon^2$ is much larger than the $L^2$ norm $M:=\|\dist(Du,O(2,3))\|_{L^2(B_1)}$ of the strain.
The rest is the Gaussian curvature which the mollification creates, the \emph{created charge}. On each scale between $M^{1/2}$ and $1$ it is therefore at least of order one in $L^1$. Our main analytic estimate (Theorem~\ref{thm:createdcharge}) states that, for iterated mollification on the dyadic scales, the created charges of all scales together are bounded in $L^1$ by the bending.
Since there are $\approx\frac12\log_2\frac1M$ dyadic scales between $M^{1/2}$ and $1$, the bending is at least of order $\log\frac1M$. As for vortices in the Ginzburg--Landau model \cite{Sandier98,Jerrard99,SandierSerfaty,AlbertiBaldoOrlandi2005} and for dislocations \cite{ContiGarroniMueller2011}, the energy sits in the scale-invariant term of the functional, and the logarithm counts dyadic scales, which here are the scales of the mollification.
For plates, the Gaussian curvature is expressed through the unnormalized normal $\partial_1u\times\partial_2u$ by a version of Gauss' formula without denominators (Lemma~\ref{lemma:gauss}), and the resulting error terms are controlled by summing their contributions over scales (Lemma~\ref{lemma:secondmoments}).
A sketch of the proof is given in Section~\ref{subsectionsketch}.

This paper is organized as follows. In Section~\ref{sec:results} we state the results for plates and for three-dimensional elasticity, and compare them with previous results. Section~\ref{sec:fvkproblem} states the result for the F\"oppl--von K\'arm\'an problem, together with a sketch of the proof in this simpler setting.
Section~\ref{sec:tools} contains the analytic tools: iterated mollification, the bound for the created charge, and the second moments of the local variance. In Section~\ref{sec:lobe} we introduce the lobe functional and show that non-planar d-cones have lobes.
Sections~\ref{sec:fvk}, \ref{sec:nl} and~\ref{sec:3d} contain the proofs for the F\"oppl--von K\'arm\'an, the plate, and the three-dimensional problem, respectively.

\section{Setting and results}\label{sec:results}

We first fix some notation. We write $B_r:=\{x\in\R^2:|x|<r\}$ and use polar coordinates $x=\rho(\cos\theta,\sin\theta)=\rho e^{i\theta}$, with $e_\rho:=(\cos\theta,\sin\theta)$ and $e_\theta:=(-\sin\theta,\cos\theta)$.
Norms of matrices and tensors are Euclidean (Frobenius) norms.
For a scalar function $\phi$ we write $\nabla\phi$ for its gradient, and for a vector-valued map $u$ we write $Du$ for its Jacobian matrix. We keep the customary $\nabla y$ and $\nabla w$ for three-dimensional deformations and in-plane displacements, and we write $\nabla\phi$ also for the generic vector-valued functions of Section~\ref{sec:mollif}. Higher derivatives are always written $D^2\phi$, $D^k\phi$. For a $2\times2$ matrix $A$, $\cof A$ denotes the cofactor matrix, so that $\det(A+B)=\det A+\cof A:B+\det B$. For a symmetric matrix field $A$ we set $\mathrm{curl}\,\mathrm{curl}\,A:=\partial_{22}A_{11}+\partial_{11}A_{22}-2\partial_{12}A_{12}$, so that $\int\psi\,\mathrm{curl}\,\mathrm{curl}\,A\dx=\int A:\cof D^2\psi\dx$ for $\psi\in C^2_c(\R^2)$. For $X,Y\in\R^2$ we write $X\times Y:=X_1Y_2-X_2Y_1$, and for a vector field $b$ on $\R^2$ we set $\mathrm{curl}\,b:=\partial_1b_2-\partial_2b_1=\nabla\times b$, so that $\int V\times\nabla\eta\dx=\int\eta\,\mathrm{curl}\,V\dx$ for $V\in C^1$ and $\eta\in C^1_c$. On $\R^3$, $\times$ and $\mathrm{curl}$ are the usual ones.

\subsection{Main results}\label{sec:mainresults}
As in the introduction, let $\Gamma\in C^2(\R/2\pi\mathbb Z;S^2)$ with $|\Gamma'|=1$, and let $u_c(x):=\rho\,\Gamma(\theta)$ be the d-cone. Then $Du_c=\Gamma\otimes
e_\rho+\Gamma'\otimes e_\theta$, so $Du_c(x)\in O(2,3):=\{F\in\R^{3\times2}:F^TF=\mathrm{Id}\}$ for $x\ne0$. The geodesic curvature of $\Gamma$ is $\kappa_g:=\Gamma''\cdot(\Gamma\times\Gamma')$, and $|D^2u_c|=|\Gamma+\Gamma''|/\rho=|\kappa_g(\theta)|/\rho$. The d-cone is planar (a plane disk) iff $\kappa_g\equiv0$, i.e.\ iff $\Gamma$ is a great circle. Let
\begin{gather*}
 \Eplate_h(u):=\int_{B_1}\dist^2(Du,O(2,3))+h^2|D^2u|^2\dx,\\
 \mathcal A_{\rm NL}:=\{u\in W^{2,2}(B_1;\R^3):\ u=u_c,\ Du=Du_c\text{ on }\partial B_1 \text{ in the sense of traces}\}.
\end{gather*}

\begin{figure}[t]
\centering
\includegraphics[width=\textwidth]{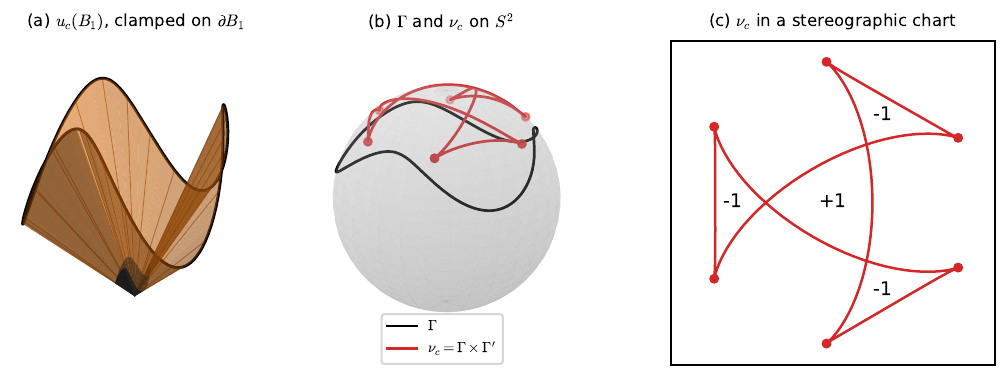}
\caption{(a) A d-cone $u_c(x)=|x|\,\Gamma(\theta)$ (the image of $B_1$). (b) The curve $\Gamma$ and the loop of normals $\nu_c=\Gamma\times\Gamma'$ on $S^2$. Since $\nu_c'=-\kappa_g\Gamma'$, $\nu_c$ has cusps at the six zeros of $\kappa_g$. (c) $\nu_c$ in a stereographic chart  with the values of the integer $2$-chain it bounds, normalized to $0$ near the south pole; 
its total area on the sphere vanishes. 
The values are not constant. By Stokes' theorem this is equivalent to Lemma~\ref{lemma:nonneutral}\ref{lemma:nonneutral:b} for this cone. The regions with the values $\pm1$ are the lobes of the cone.}\label{fig:dcone}
\end{figure}

\begin{theorem}[Nonlinear plates]\label{thm:nl}
Let $\Gamma\in C^2(\R/2\pi\mathbb Z;S^2)$ with $|\Gamma'|=1$, and assume $\kappa_g=\Gamma''\cdot(\Gamma\times\Gamma')\not\equiv0$. There is $c>0$, depending only on $\Gamma$, such that for any $h\in(0,1]$ and any $u\in\mathcal A_{\rm NL}$
\begin{equation*}
 \Eplate_h(u)\ge c\,h^2\log\tfrac1h .
\end{equation*}
\end{theorem}
Since $\dist(F,O(2,3))\le|F^TF-\mathrm{Id}|$ for $F\in\R^{3\times2}$,
the same lower bound holds for the energy $\int|Du^TDu-\mathrm{Id}|^2+h^2|D^2u|^2\dx$ used in \cite{BKN,MullerOlbermann}.

Theorem~\ref{thm:nl} is equivalent to  an estimate relating bending and stretching of any competitor.
\begin{theorem}[Logarithmic interpolation inequality]\label{thm:interp}
Let $\Gamma$ be as in Theorem~\ref{thm:nl}. There are $c>0$ and $C$, depending only on $\Gamma$, such that every $u\in\mathcal A_{\rm NL}$ satisfies $\|\dist(Du,O(2,3))\|_{L^2(B_1)}>0$ and
\begin{equation*}
 \int_{B_1}|D^2u|^2\dx\ge c\log\frac1{\|\dist(Du,O(2,3))\|_{L^2(B_1)}}-C .
\end{equation*}
\end{theorem}
In particular, $\mathcal A_{\rm NL}$ contains no isometric immersion, as was known from developability of $W^{2,2}$ isometric immersions \cite{Pakzad04,HornungApprox}.
Theorem~\ref{thm:interp} is proved in Section~\ref{sec:nlproof}. The proof uses the analytic tools of Section~\ref{sec:tools}, in particular the bound for the Gaussian curvature created by mollification (Theorem~\ref{thm:createdcharge}), and the lobe functional of Section~\ref{sec:lobe}. It follows the steps of the proof for the F\"oppl--von K\'arm\'an problem (Section~\ref{sec:fvk}), which is sketched in Section~\ref{subsectionsketch}. Theorem~\ref{thm:nl} then follows from Lemma~\ref{lemmaequivalence}.

\begin{lemma}[Equivalence]\label{lemmaequivalence}
Let $\mathcal S\subset[0,\infty)^2$ be a set of pairs $(M,\mathcal B)$. The following are equivalent:
\begin{enumerate}
\item\label{lemmaequivalence:a} there is $c>0$ such that $M^2+h^2\mathcal B\ge c\,h^2\log\frac1h$ for all $(M,\mathcal B)\in\mathcal S$ and all $h\in(0,1]$;
\item\label{lemmaequivalence:b} there are $c>0$ and $C$ such that $M>0$ and $\mathcal B\ge c\log\frac1M-C$ for all $(M,\mathcal B)\in\mathcal S$.
\end{enumerate}
In particular, Theorem~\ref{thm:nl} and Theorem~\ref{thm:interp} are equivalent.
\end{lemma}
\begin{proof}
\ref{lemmaequivalence:a}$\Rightarrow$\ref{lemmaequivalence:b}. Let $(M,\mathcal B)\in\mathcal S$. Dividing by $h^2$,
\begin{equation}\label{eqtheonl1}
 \mathcal B+ \frac{M^2}{h^2}\ge c \log \frac1h \qquad\text{for all } h\in (0,1].
\end{equation}
If $M=0$, the right-hand side is unbounded as $h\to0$, and the left-hand side is not. Hence $M>0$.
If $M\le 1$, we use \eqref{eqtheonl1} with $h:=M$ and obtain $\mathcal B+1\ge c\log\frac1M$. If $M> 1$, then
$\log\frac1M<0$ and the same bound holds. This is \ref{lemmaequivalence:b}, with the same $c$ and $C=1$.

\ref{lemmaequivalence:b}$\Rightarrow$\ref{lemmaequivalence:a}. Let $c_0$, $C_0$ be the constants in \ref{lemmaequivalence:b}. We may assume $C_0>0$. Let $h_0:=e^{-4C_0/c_0}\in(0,1)$, so that $\frac{c_0}4\log\frac1h\ge C_0$ for $h\in(0,h_0]$, and let $(M,\mathcal B)\in\mathcal S$.

Consider first $h\in (0,h_0]$. If $M^2\ge h^2\log\frac 1h$, then $M^2+h^2\mathcal B\ge h^2\log\frac1h$. Otherwise
$M^2<h^2\log\frac1h\le h$, since $h\log\frac1h\le1$. Then $\log\frac1M\ge\frac12\log\frac1h$, so that
$\mathcal B\ge \frac {c_0}2\log\frac1h-C_0\ge \frac {c_0}4\log\frac1h$.
In both cases $M^2+h^2\mathcal B\ge c_*h^2\log\frac1h$, with $c_*:=\min\{1,\frac{c_0}4\}$.

Consider now $h\in (h_0,1]$. Since $h^2\log\frac1h\le1$,
\begin{equation*}
 M^2+h^2\mathcal B\ge M^2+h_0^2\mathcal B\ge c_*h_0^2\log\frac1{h_0}\ge \left(c_*h_0^2\log\frac1{h_0}\right)\,h^2\log\frac1h ,
\end{equation*}
and \ref{lemmaequivalence:a} follows.

For the last assertion, let $\mathcal S$ be the set of the pairs $M:=\|\dist(Du,O(2,3))\|_{L^2(B_1)}$, $\mathcal B:=\int_{B_1}|D^2u|^2\dx$ with $u\in\mathcal A_{\rm NL}$, so that $\Eplate_h(u)=M^2+h^2\mathcal B$.
\end{proof}

We next turn to three-dimensional elasticity.
We write $I_h:=(-\frac h2,\frac h2)$ and, for $y\in W^{1,2}(B_1\times I_h;\R^3)$, define the energy per unit thickness by
\begin{equation*}
 \Ethreed_h(y):=\frac1h\int_{B_1\times I_h}\dist^2(\nabla y,SO(3))\dx .
\end{equation*}
The cone is extended to three dimensions by the Kirchhoff--Love ansatz, $y_c(x',x_3):=u_c(x')+x_3\nu_c(\theta)$ with $\nu_c=\Gamma\times\Gamma'$ its unit normal.  The sheet is clamped on its lateral boundary:
\begin{equation*}
 \mathcal A^{\rm 3d}_h:=\{y\in W^{1,2}(B_1\times I_h;\R^3):\ y=y_c\text{ on }\partial B_1\times I_h
 \text{ in the sense of traces}
 \}.
\end{equation*}
The top and bottom faces $B_1\times\{\pm\frac h2\}$ are free.
\begin{theorem}[Three-dimensional elasticity]\label{thm:3d}
Let $\Gamma$ be as in Theorem \ref{thm:nl}. There is $c>0$, depending only on $\Gamma$, such that $\Ethreed_h(y)\ge c\,h^2\log\frac1h$ for all $h\in(0,1]$ and all $y\in\mathcal A^{\rm 3d}_h$.
\end{theorem}
The proof is given in Section~\ref{sec:3d}.

\begin{proposition}[Upper bounds]\label{prop:upper}
Let $\Gamma\in C^2(\R/2\pi\mathbb Z;S^2)$ with $|\Gamma'|=1$. There is $C$, depending only on $\Gamma$, such that for any $h\in(0,1]$
\begin{equation*}
 \inf_{\mathcal A_{\rm NL}}\Eplate_h\le\|\kappa_g\|^2_{L^2((0,2\pi))}h^2\log\tfrac1h+Ch^2,\qquad
 \inf_{\mathcal A^{\rm 3d}_h}\Ethreed_h\le\tfrac1{12}\|\kappa_g\|^2_{L^2((0,2\pi))}h^2\log\tfrac1h+Ch^2 .
\end{equation*}
\end{proposition}
\begin{proof}
\proofstep{Plates.} Let $\psi\in C^\infty([0,\infty))$ with $\psi(r)=r$ for $r\ge\frac12$, $\psi=0$ on $[0,\frac14]$, and $u:=h\psi(\rho/h)\,u_c/\rho$.
In $B_{h/2}$ it obeys
$|Du|\le C$ and $|D^2u|\le C/h$,
which contribute at most  $Ch^2$ to the energy.
In $B_1\setminus B_{h/2}$ we have $u=u_c$, the membrane term vanishes, and the energy is at most $h^2\int_{h/2}^1\int_0^{2\pi}\kappa_g^2\dtheta\,\frac{\dd\rho}\rho=\|\kappa_g\|_2^2h^2\log\frac2h$.

\proofstep{Three dimensions.} Let $u$ be the plate competitor,
set $n:=\partial_1 u \times \partial_2 u$ and $y:=u+x_3 n$.
For $\rho\ge h/2$,
$n=\nu_c$ and $y=y_c$, so $y\in \mathcal A^{\rm 3d}_h$.
From $\nabla y_c=(Du_c,\nu_c)+x_3(D\nu_c,0)$, $(Du_c,\nu_c)\in SO(3)$ and $|D\nu_c|=|\kappa_g|/\rho$ we obtain $\dist(\nabla y_c,SO(3))\le |x_3|\,|\kappa_g|/\rho$. Therefore
the energy in $(B_1\setminus B_{h/2})\times I_h$ is bounded by $\frac1h\cdot\frac{h^3}{12}\|\kappa_g\|_2^2\int_{h/2}^1\frac{\dd\rho}\rho=\frac{h^2}{12}\|\kappa_g\|_2^2\log\frac2h$. In $B_{h/2}\times I_h$, $\dist(\nabla y,SO(3))\le C$, which contributes $\le Ch^2$.
\end{proof}
This shows that the scaling in Theorem~\ref{thm:nl} and Theorem~\ref{thm:3d} is optimal.

\subsection{Comparison with previous results}\label{sec:context}

(i) \emph{Pinned apex.}
M\"uller and Olbermann \cite{MullerOlbermann} assumed
$u(0)=0$ in addition to $u=u_c$ on $\partial B_1$. Improving \cite{BKN}, they showed that the minimal energy divided by $h^2$ lies between $C_1\log\frac1h-C_1\log\log\frac1h-C$ and $C_1\log\frac1h+C$, where $C_1:=\|\kappa_g\|^2_{L^2((0,2\pi))}$ is the optimal constant, matching the bound in Proposition~\ref{prop:upper}.
Their energy has $|Du^TDu-\mathrm{Id}|^2$ in place of $\dist^2(Du,O(2,3))$, which is a minor change. Their argument compares the map with the cone along rays from the pinned apex and does not extend to a free apex.

(ii) \emph{Clamped data, $L^p$ bending.}
In the
F\"oppl--von K\'arm\'an setting
(Section~\ref{sec:fvkproblem})
Olbermann \cite{OlbermannBVP} introduced
a weighted degree of $\nabla u$ which is fixed by the boundary data,
our lobe functional, and combined it with an interpolation inequality for $\det D^2u$ between the membrane norm ($W^{-2,2}$) and the bending norm ($L^{p/2}$), which requires $p>2$. For the nonlinear energy no suitable test function for $\Det(u)=\sum_\ell\det D^2u^\ell$ was available \cite[Remark 2.2(iv)]{OlbermannBVP}. The vector field of Section~\ref{sec:nl} plays this role here. {For $p=2$, the logarithmic inequalities
of Theorems~\ref{thm:interp} and~\ref{thm:fvkinterp} obtained by
iterated mollification take the place of the interpolation inequality.}

(iii) \emph{Convexity.} Gladbach and Olbermann \cite{GladbachOlbermann} consider a sector of opening $2\alpha<\pi$, clamped to the regular cone $|x|$ on its curved boundary only (straight edges and apex free), with $L^2$ bending. For F\"oppl--von K\'arm\'an competitors
(Section~\ref{sec:fvkproblem})
whose out-of-plane displacement is convex, they prove that the minimal energy  lies between $2\alpha h^2\log\frac1h-Ch^2\log\log\frac1h$ and $2\alpha h^2(\log\frac1h+C)$. Convexity excludes the wrinkling competitors. Theorem~\ref{thm:fvk}
does not need convexity, but it cannot treat a sector.

\subsection{Formal verification and use of AI}\label{sec:lean}
  Theorems~\ref{thm:nl}, \ref{thm:interp}, \ref{thm:3d}, \ref{thm:fvk} and~\ref{thm:fvkinterp}, the upper bounds of Proposition~\ref{prop:upper} and
  Remark~\ref{rem:fvkupper} with their explicit constants,
  and Corollary~\ref{cor:annulus} (for
  competitors of class $C^2$) have been formalized in the proof assistant Lean~4 \cite{Lean4}, version \texttt{4.36.0}, using the library Mathlib \cite{Mathlib} in the release \texttt{v4.36.0}.
For Sobolev spaces, the rigidity estimate of \cite{FJM02} and the Gagliardo--Nirenberg inequality, the formalization uses the library from
\cite{Conti2026rigidity}, whose Sobolev-space part, including the definition of weak derivatives used in our statements, builds on \cite{ArmstrongKempe2026}.
  The code is available at \cite{LeanCode}.

The statements are collected in two files, which import only Mathlib. The file \texttt{ClampedCone/\allowbreak StatementSmooth.lean} is a simplified version of our results for easy verification by the reader. For each of the three problems, it states the lower bound and the upper bound together, for a curve $\Gamma$, resp.\ a function $\varphi$ (Section~\ref{sec:fvkproblem}), of class $C^2$, and for plates and for the F\"oppl--von K\'arm\'an problem also the logarithmic interpolation inequality.
The competitors are of class $C^2$ up to the boundary ($C^1$ for the in-plane displacement and in three dimensions), and
satisfy the clamped boundary conditions in the classical sense.
The file \texttt{ClampedCone/\allowbreak Statement.lean} states 
the lower bounds and the interpolation inequalities for Sobolev competitors, with
boundary conditions imposed by
requiring that the competitor, extended by the cone, belongs to $W^{2,2}_{\rm loc}$ (resp.\ $W^{1,2}_{\rm loc}$).

The formalization follows the proofs given here, with the following main deviations. The iterated mollification of Section~\ref{sec:tools} is stopped at a finest
  scale, so that the identities of Lemma~\ref{lemma:charge}\ref{lemma:charge:c} and Lemma~\ref{lemma:defect}\ref{lemma:defect:a} are finite sums. The constants do not
depend on the finest scale.
  The lobe functional is averaged over the circles $\partial B_r$, $\frac43<r<\frac83$, by means of a fixed radial cutoff, so that
  Stokes' theorem (Lemma~\ref{lemma:Lambda}) becomes an integration by parts on $\R^2$. The theorems are first proved for competitors of class $C^2$, and the lower
  bounds are then extended to Sobolev competitors by mollification.
The interpolation inequalities for Sobolev competitors are obtained from the lower bounds
  through Lemma~\ref{lemmaequivalence}.
  Further minor deviations are described in the repository. The formalization was written by the AI models Claude Opus 5.5 and Fable
  5.2 (Anthropic) under the guidance of the authors. The same models were also used in the preparation of the paper---see the statement at the end of the paper.

\section{The F\"oppl--von K\'arm\'an problem, and a sketch of the proof}\label{sec:fvkproblem}
\subsection{Lower bounds for the F\"oppl--von K\'arm\'an problem}
The F\"oppl--von K\'arm\'an (FvK) version of the problem has the same structure, with a scalar out-of-plane displacement in place of the map into $\R^3$, and a linearized strain in place of the metric.
Let $\varphi\in C^2(\R/2\pi\mathbb Z)$ satisfy
\begin{equation}\label{eq:dcone}
 \int_0^{2\pi}(\varphi'^2-\varphi^2)\dtheta=0,
\end{equation}
let $\kFvK:=\varphi+\varphi''$, and define the reference cone (still denoted by $u_c$) by
\begin{gather*}
 u_c(\rho e^{i\theta}):=\rho\,\varphi(\theta),\qquad
 w_c(\rho e^{i\theta}):=\rho\,\big(\alpha(\theta)e_\rho+\beta(\theta)e_\theta\big),\\
 \alpha:=-\frac12\varphi^2,\qquad\beta(\theta):=\frac12\int_0^\theta(\varphi^2-\varphi'^2)\dtheta' .
\end{gather*}
Condition \eqref{eq:dcone} is what makes $\beta$ periodic, so that $w_c$ is well defined. Geometrically, it states that the gradient loop $\varphi e_\rho+\varphi'e_\theta$ of $u_c$ encloses zero signed area (Figure~\ref{fig:loop}).
With
\begin{equation*}
 e(w,u):=\mathrm{sym}\,\nabla w+\tfrac12\nabla u\otimes\nabla u
\end{equation*}
one checks $e(w_c,u_c)=0$ on $\R^2\setminus\{0\}$: the $\rho\rho$, $\theta\theta$ and $\rho\theta$ components are $\alpha+\frac12\varphi^2$, $\alpha+\beta'+\frac12\varphi'^2$ and $\frac12\alpha'+\frac12\varphi\varphi'$. Hence $(w_c,u_c)$ is an exact FvK isometry, conical with apex $0$.
The function $u_c$ is affine iff $\kFvK\equiv0$, and $|D^2u_c|=|\kFvK(\theta)|/\rho$. 
Thus $\kFvK$ measures the curvature of the cone, and plays the role of the geodesic curvature $\kappa_g$ of Section \ref{sec:mainresults}. 
If $\kFvK\not\equiv0$ we call the cone non-planar, as for plates. 
The functions $\alpha,\beta$ are not used again. Let
\begin{align*}
 \EFvK_h(w,u)&:=\int_{B_1}|e(w,u)|^2+h^2|D^2u|^2\dx,\\
 \mathcal A_{\rm FvK}&:=\{(w,u)\in W^{1,2}(B_1;\R^2)\times W^{2,2}(B_1):\ w=w_c,\ u=u_c,\ \nabla u=\nabla u_c\text{ on }\partial B_1\},
\end{align*}
with boundary data understood in the sense of traces.

\begin{theorem}[FvK]\label{thm:fvk}
Let $\varphi\in C^2(\R/2\pi\mathbb Z)$ satisfy
\eqref{eq:dcone} and
$\kFvK=\varphi+\varphi''\not\equiv0$. There is $c>0$, depending only on $\varphi$, such that for any $h\in(0,1]$ and any $(w,u)\in\mathcal A_{\rm FvK}$
one has
\begin{equation*}
 \EFvK_h(w,u)\ge c\,h^2\log\tfrac1h .
\end{equation*}
\end{theorem}

\begin{remark}[Upper bound]\label{rem:fvkupper}
The scaling is optimal. Indeed, the construction of Proposition \ref{prop:upper} using $u(\rho e^{i\theta}):=h\psi(\rho/h)\varphi(\theta)$ and $w:=h\psi(\rho/h)\,w_c/\rho$ leads to
\begin{equation*}
 \inf_{\mathcal A_{\rm FvK}}\EFvK_h\le\|\kFvK\|^2_{L^2((0,2\pi))}h^2\log\tfrac1h+Ch^2 .
\end{equation*}
\end{remark}

As for plates, {the lower bound is equivalent to} a bound on bending in terms of stretching.
\begin{theorem}[Logarithmic interpolation inequality, FvK]\label{thm:fvkinterp}
Let $\varphi$ be as in Theorem~\ref{thm:fvk}. There are $c>0$ and $C$, depending only on $\varphi$, such that every $(w,u)\in\mathcal A_{\rm FvK}$ satisfies $\|e(w,u)\|_{L^2(B_1)}>0$ and
\begin{equation*}
 \int_{B_1}|D^2u|^2\dx\ge c\log\frac1{\|e(w,u)\|_{L^2(B_1)}}-C .
\end{equation*}
\end{theorem}
{Theorem~\ref{thm:fvk} and Theorem~\ref{thm:fvkinterp} are equivalent by Lemma~\ref{lemmaequivalence}, applied to the set of the pairs $M:=\|e(w,u)\|_{L^2(B_1)}$, $\mathcal B:=\int_{B_1}|D^2u|^2\dx$ with $(w,u)\in\mathcal A_{\rm FvK}$, for which $\EFvK_h(w,u)=M^2+h^2\mathcal B$.}

\subsection{Sketch of the main argument}
\label{subsectionsketch}

The complete proof for the F\"oppl--von K\'arm\'an problem is given in Section~\ref{sec:fvk}.
The changes for plates and for three-dimensional elasticity are mentioned at the end of this subsection, and are carried out in Sections~\ref{sec:nl} and~\ref{sec:3d}.

  \emph{A line integral along the gradient loop.} The gradient of the d-cone $u_c$ is constant along rays, and on every circle $\partial B_r$ it traces the same closed
  curve $\gamma_c(\theta)=\varphi(\theta)e_\rho+\varphi'(\theta)e_\theta$. We fix a vector field $b\in C^\infty_c(\R^2;\R^2)$ on the plane
  of gradients and integrate it along this curve,
  \begin{equation*}
   \lambda_c:=\int_0^{2\pi}b(\gamma_c)\cdot\gamma_c'\dtheta .
  \end{equation*}
  The same number is obtained on every circle around the apex, however small. For a general map $u$ we use the circle $\partial B_2$, which lies outside the sheet, and
  define the \emph{lobe functional},
  \begin{equation*}
   \Lambda(u):=\int_0^{2\pi}b\big(\nabla u(2e^{i\theta})\big)\cdot\partial_\theta\big[\nabla u(2e^{i\theta})\big]\dtheta .
  \end{equation*}
{If $(w,u)\in \mathcal A_{\rm FvK}$, we extend $u$ by $u_c$ and $w$ by $w_c$ outside $B_1$. The extension of $u$ is of class $W^{2,2}_{\rm loc}$, and $\Lambda(u)=\Lambda(u_c)=\lambda_c$.}
If $u$ is a smooth map,  Stokes' theorem yields
\begin{equation}\label{eq:stokesdisk}
 \Lambda(u)=\int_{B_2}\zeta(\nabla u)\det D^2u\dx ,
 \hskip1cm \zeta:=\mathrm{curl}\,b.
\end{equation}
(To see this one computes, for example using the chain rule in components, that the vector field $V$ with components $V_j:=b(\nabla u)\cdot\partial_j\nabla u$ has $\curl V=(\curl b)(\nabla u) \det D^2u$.)
Therefore $\Lambda(u)$ is the total Gaussian curvature of $u$ in $B_2$, weighted by a function of the gradient. 

\begin{figure}[t]
\centering
\includegraphics{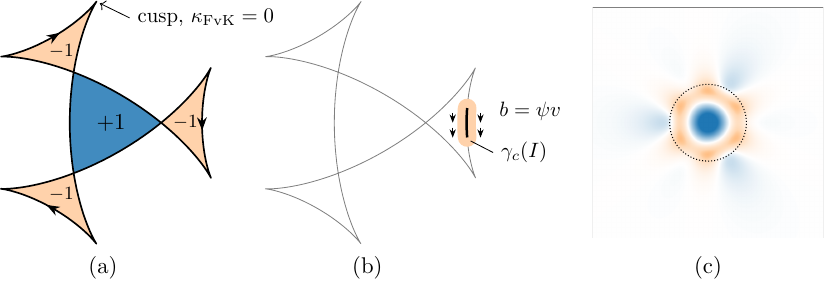}

\caption{The gradient loop $\gamma_c$ for $\varphi=2+\cos3\theta$, which satisfies \eqref{eq:dcone}; the arrows indicate the orientation. The loop has cusps at the zeros of $\kFvK$. (a) The lobes: the winding number of $\gamma_c$ is $+1$ in the central region and $-1$ 
in the three outer ones.
(b) The construction in the proof of Lemma~\ref{lemma:nonneutral}: 
a field $b=\psi v$ with $v=\gamma_c'(\theta_0)$ and $\psi$ a cutoff near a 
short arc $\gamma_c(I)$ which the loop traverses only once has $\int_0^{2\pi}b(\gamma_c)\cdot\gamma_c'\dtheta>0$. 
(c) The Gaussian curvature of $u_{c,1}$, 
   the mollification of this cone with a mollifier supported in $\overline B_{1/4}$ (dotted circle). 
   It is positive in the core (dark) and negative in the ring around it (light), and its integral vanishes. 
   The points where $\nabla u_{c,1}$ lies in the central lobe carry the curvature $A$, and those where it lies in the outer lobes carry $-A$, where $A\approx4.76$ is the area of the central lobe.}

\label{fig:loop}
\end{figure}

\emph{Why $\lambda_c$ does not vanish.}
If the cone is not planar
then
we can choose $b$ so that
$\lambda_c\ne0$. At first sight this may be surprising.
The (distributional) Gaussian curvature of any cone is a measure proportional to $\delta_0$. For  d-cones the coefficient is 0, so that
\eqref{eq:stokesdisk} would suggest $\lambda_c=0$. But \eqref{eq:stokesdisk} does not hold for the d-cone $u_c$, since the test function $\zeta(\nabla u_c)$ is not continuous at the origin.

What $\lambda_c$ measures can be seen in the plane of gradients. By Stokes' theorem,
\begin{equation*}
 \lambda_c=\int_{\R^2}\zeta(p)\,m_c(p)\,\dd p ,
\end{equation*}
where $m_c(p)\in\mathbb Z$ is the winding number of $\gamma_c$ around $p$. In Figure~\ref{fig:loop}(a) it is $+1$ in the central region and $-1$ in the three outer ones. We call the regions enclosed by $\gamma_c$ in which $m_c\ne0$ the \emph{lobes} of the cone. The integral of $m_c$ is the signed area enclosed by $\gamma_c$, which vanishes by \eqref{eq:dcone}, but by 
Lemma~\ref{lemma:nonneutral}\ref{lemma:nonneutral:a} $m_c$ itself is not identically zero if the cone is not planar. 
The same $m_c$ is also the degree of any smooth gradient field $\nabla u$ on $B_2$ which equals $\gamma_c$ on $\partial B_2$: by the area formula, $\int_{B_2\cap\{\nabla u\in E\}}\det D^2u\dx=\int_Em_c\,\dd p$ for every Borel set $E\subset\R^2$. The functional $\Lambda(u)$ is this degree weighted with $\zeta$, as introduced by Olbermann
  \cite[Lemma~4.2]{OlbermannBVP}. We defined it as the line integral to emphasize that it only depends on the boundary values.
The points where $\nabla u$ lies in the central lobe carry a net positive Gaussian curvature, those where it lies in an outer lobe a net negative one, and in total they cancel. With a weight constant on the lobes one sees their sum, which is zero. A weight which is not constant tells the lobes apart. This is the precise form of the statement in the introduction that the apex is neutral in the way a multipole is.

For the cone, $\gamma_c'=(\varphi+\varphi'')\,e_\theta=\kFvK\,e_\theta$, and therefore
\begin{equation*}
 \lambda_c=\int_0^{2\pi}\kFvK(\theta)\,b\big(\gamma_c(\theta)\big)\cdot e_\theta\dtheta .
\end{equation*}
For non-planar cones $\kFvK$ is nonzero on a set of positive measure, so that for a generic choice of $b$
the integrand is not identically zero.
Cancellations are possible, since $\gamma_c$ may pass several times through the same point.
The curve $\gamma_c$ reverses its direction where $\kFvK$ changes sign (Figure~\ref{fig:loop}). {Lemma~\ref{lemma:nonneutral}\ref{lemma:nonneutral:a} shows that $b$ can be supported so close to a short arc of $\gamma_c$ that no cancellation occurs (Figure~\ref{fig:loop}(b)). In particular, every non-planar cone has lobes.
From now on $b$ is such a field, and we may assume $\lambda_c>0$.}

\emph{Every mollification carries the charge $\lambda_c$.} For a competitor, which is of class $W^{2,2}$, \eqref{eq:stokesdisk} still holds, by approximation. The difficulty is that the membrane energy controls its Gaussian curvature only in $H^{-2}$, and the weight $\zeta(\nabla u)$ is only as smooth as $\nabla u$. We therefore work with the mollifications $u_\varepsilon$ of the extended competitor. They are smooth, and \eqref{eq:stokesdisk} holds for them as well. Around $\partial B_2$ they are mollifications of the cone, so that $\Lambda(u_\varepsilon)$ is close to $\lambda_c$ if $\varepsilon$ is small
(this is the reason for picking a radius larger than 1). Hence there is $\varepsilon_0>0$ with
\begin{equation}\label{eq:sketchcharge}
 \int_{B_2}\zeta(\nabla u_\varepsilon)\det D^2u_\varepsilon\dx\ge\tfrac34\lambda_c\qquad\text{for all }\varepsilon\in(0,\varepsilon_0].
\end{equation}
Every mollification of a competitor carries a weighted Gaussian curvature of order $\lambda_c$. For the cone itself this can be seen directly: by homogeneity, the mollification of $u_c$ on the scale $\varepsilon$ is $\varepsilon\,u_{c,1}(x/\varepsilon)$, with $u_{c,1}$ the mollification on the scale $1$. Its Gaussian curvature is of order $\varepsilon^{-2}$ at distance of order $\varepsilon$ from the apex, and its $L^1$ norm does not depend on $\varepsilon$ (Figure~\ref{fig:loop}(c)).

  \emph{Mollification creates charge.} The Gaussian curvature of $u$ is controlled by the membrane energy in $H^{-2}$, since
  $\det D^2u=-\mathrm{curl}\,\mathrm{curl}\,e(w,u)$. This allows us to control the mollification of the Gaussian curvature of $u$. The remainder is the curvature created (or destroyed) by the mollification.  We write
  \begin{equation*}
   \det D^2u_\varepsilon=(\det D^2u)_\varepsilon+\mathcal Q_\varepsilon,\qquad\mathcal Q_\varepsilon:=\det D^2u_\varepsilon-(\det D^2u)_\varepsilon .
  \end{equation*}
As in the introduction, we think of the Gaussian curvature as a charge density, and we call $\mathcal Q_\varepsilon$ the \emph{created charge}.
    By \eqref{eq:sketchcharge},
  \begin{equation*}
   \tfrac34\lambda_c\le\int_{B_2}\zeta(\nabla u_\varepsilon)\,(\det D^2u)_\varepsilon\dx+\int_{B_2}\zeta(\nabla u_\varepsilon)\,\mathcal Q_\varepsilon\dx .
  \end{equation*}
  Since $e(w,u)$ vanishes outside $B_1$, $(\det D^2u)_\varepsilon$ vanishes outside $B_{3/2}$ {(we assume $\varepsilon_0\le\frac12$)}, and the first integral may be taken over $\R^2$. We
  move the mollification, and then both derivatives, to the test function:
  \begin{equation*}
   \int_{\R^2}\zeta(\nabla u_\varepsilon)\,(\det D^2u)_\varepsilon\dx=\int_{\R^2}\big(\zeta(\nabla u_\varepsilon)\big)_\varepsilon\det D^2u\dx=-\int_{B_1}e(w,u):\cof
  D^2\big(\zeta(\nabla u_\varepsilon)\big)_\varepsilon\dx .
  \end{equation*}
  Since the derivatives fall on the mollifier, $|D^2(\zeta(\nabla u_\varepsilon))_\varepsilon|\le C\varepsilon^{-2}\|\zeta\|_\infty$, and this term is at most
  $C\varepsilon^{-2}\|e(w,u)\|_{L^2}$. It is below $\frac14\lambda_c$ if $\varepsilon\ge C\|e(w,u)\|_{L^2}^{1/2}$. The second integral is at most
  $\|\zeta\|_\infty\|\mathcal Q_\varepsilon\|_{{L^1(B_2)}}$.
Hence
  \begin{equation}\label{eq:sketchlower}
   \|\mathcal Q_\varepsilon\|_{{L^1(B_2)}}\ge\frac{\lambda_c}{2\|\zeta\|_\infty}\qquad\text{whenever }C\|e(w,u)\|_{L^2}^{1/2}\le\varepsilon\le\varepsilon_0 .
  \end{equation}
  On each of these scales, the mollification has to create the charge which the boundary data require, and which the membrane energy does not allow $u$ itself to
  carry.

\emph{Creating charge costs bending.}
{The extension by the cone has infinite bending, since $|D^2u_c|=|\kFvK|/\rho$. From now on we cut it off outside $B_4$. This changes neither $u_\varepsilon$ nor $\mathcal Q_\varepsilon$ on $B_2$, so that \eqref{eq:sketchlower} still holds, and now $\|D^2u\|^2_{L^2(\R^2)}\le\int_{B_1}|D^2u|^2\dx+C$.}
  We use a commutator estimate. Fix $x$, and let $ A:=D^2u_\varepsilon(x)$, the mean of $D^2u$ with respect to the mollification kernel centred at $x$.
  Since $\det$ is a quadratic form,
  \begin{equation*}
   \det D^2u(y)=\det A+\cof A:\big(D^2u(y)-A\big)+\det\big(D^2u(y)-A\big) .
  \end{equation*}
  We average in $y$ with the same kernel. The left-hand side becomes $(\det D^2u)_\varepsilon(x)$, and the linear term drops out, because $A$ is the mean. Hence
  the created charge at $x$ is minus the average of $\det(D^2u-A)$. Since $|\det B|\le\frac12|B|^2$, in absolute value it is
  at most half of the local variance, $|\mathcal Q_\varepsilon|\le\frac12\big((|D^2u|^2)_\varepsilon-|D^2u_\varepsilon|^2\big)$. Integrating over $x$, we see that it
  is bounded by the bending which the mollification removes:
  \begin{equation*}
   \|\mathcal Q_\varepsilon\|_{L^1}\le\tfrac12\big(\|D^2u\|_{L^2}^2-\|D^2u_\varepsilon\|_{L^2}^2\big) .
  \end{equation*}
{At a single scale this is of little use: together with \eqref{eq:sketchlower} it only shows that the bending is at least of order $\lambda_c$.}

\emph{{Iterated} mollification.}
The key trick is to consider all dyadic scales $\varepsilon_m=2^{-m}$ together.
As for Peierls--Nabarro dislocations~\cite{ContiGarroniMueller2011} we mollify successively, from the finest scale upwards, so that $u_{\varepsilon_m}$ is obtained from $u_{\varepsilon_{m+1}}$ by one mollification step with a fixed kernel, rescaled to $\varepsilon_m$. The $m$-th step removes a part $\delta_m$ of the bending, and these parts add up to at most $\|D^2u\|_{L^2}^2$. By the bound above, the charge created in the $m$-th step is at most $\frac12\delta_m$ in $L^1$. The created charge at the scale $\varepsilon_m$ consists of this charge and of the charges created in all finer steps, which are harmless. Indeed, the charge created in a step on a finer scale $\varepsilon_n$ is the divergence of a vector field of order $\varepsilon_n|D^2u|^2$, because $\det D^2u$ is a divergence. The subsequent mollification on the scale $\varepsilon_m$ moves the derivative to the kernel, and leaves a factor $\varepsilon_n/\varepsilon_m=2^{m-n}$. The finer steps therefore contribute a geometric series, and we obtain
\begin{equation*}
{\sum_{m\in\mathbb Z}\|\mathcal Q_{\varepsilon_m}\|_{L^1(\R^2)}\le C\,\|D^2u\|_{L^2(\R^2)}^2}
\end{equation*}
(proved in Theorem~\ref{thm:createdcharge}).

\emph{Counting scales.} The lower bound \eqref{eq:sketchlower} holds on every dyadic scale $\varepsilon_m$ between $C\|e(w,u)\|_{L^2}^{1/2}$ and $\varepsilon_0$, and there are at least $\frac12\log_2(1/\|e(w,u)\|_{L^2})-C$ such scales. Summing \eqref{eq:sketchlower} over them, the last estimate yields
\begin{equation*}
 \int_{B_1}|D^2u|^2\dx\ge c\log\frac1{\|e(w,u)\|_{L^2(B_1)}}-C
\end{equation*}
for every competitor, which is Theorem~\ref{thm:fvkinterp}. Theorem~\ref{thm:fvk} follows {(Lemma~\ref{lemmaequivalence})}: if the membrane energy $\|e(w,u)\|_{L^2}^2$ is below $h^2\log\frac1h$, then $\|e(w,u)\|_{L^2}\le h^{1/2}$, and the bending is at least $\frac c2\log\frac1h-C$.

The argument does not use where the created charge sits, and no localization in space is needed. For the competitor of Remark~\ref{rem:fvkupper}, which is the cone outside $B_{h/2}$, the charge created on a scale $\varepsilon\gg h$ sits at distance of order $\varepsilon$ from the apex, and it is paid for by the bending on the dyadic annulus of radius $\varepsilon$. In this example, counting the mollification scales is the same as counting the dyadic annuli around the apex, which is how the logarithm arises in the upper bound.

\emph{Plates and three-dimensional elasticity.} For plates $u$ takes values in $\R^3$, and the space of gradients is $\R^{3\times2}\cong\R^6$. Three things change.
\begin{itemize}
\item The field $b$ is pulled back from a field $b_0$ on $\R^3$ through the normal $n=\partial_1u\times\partial_2u$, so that the lobe functional is the line integral of $b_0$ along the loop of normals (Section~\ref{sec:nl}). The field $b_0$ is chosen so that its curl is radial near $S^2$. For the cone, this loop bounds an integer $2$-chain on $S^2$ that is not a multiple of $S^2$ (Section~\ref{sec:nonneutral} and Lemma~\ref{lemma:nonneutral}\ref{lemma:nonneutral:b}, Figure~\ref{fig:dcone}(c)).
\item The integrand {in \eqref{eq:stokesdisk}} is $\Det(u)=\sum_\ell\det D^2u^\ell$ times a smooth function of $Du$, up to terms quadratic in the derivative of the metric $Du^TDu$ (Gauss' formula, Lemma~\ref{lemma:gauss}). The identity $\Det(u)=-\frac12\mathrm{curl}\,\mathrm{curl}(Du^TDu-\mathrm{Id})$ replaces the membrane identity.
 After mollification, the quadratic
 terms are controlled by a second sum over all  scales,
 this time for the second moments of the local variance (Lemma~\ref{lemma:secondmoments}). Like the created charge, they are not small at a single scale, {but their sum over all scales is bounded by the bending. On each scale, the created charge and these terms together are at least of order $\lambda_c$, and this suffices.}
\item The slopes are controlled by the energy: since $|Du|^2\le4+2\dist^2(Du,O(2,3))$, the averages of $|Du|^2$ on balls of radius at least $\|\dist(Du,O(2,3))\|_{L^2}$ are bounded. This is needed for plates, since $b$ and Gauss' formula are controlled only for bounded gradients.
\end{itemize}
The three-dimensional result follows from the one for plates through the rigidity estimate of \cite{FJM02} (Section~\ref{sec:3d}).

\section{Analytic tools}\label{sec:tools}

Section~\ref{sec:mollif} introduces iterated mollification and two notions of local variance. Section~\ref{sec:charge} bounds the created charge, summed over all scales (Theorem~\ref{thm:createdcharge}). Section~\ref{sec:secondmoments} bounds second moments of the local variance, which are needed only for plates.
None of the tools in this section involves $h$.

\subsection{Iterated mollification and local variance}\label{sec:mollif}
We use iterated mollification with one fixed kernel on the dyadic scales $\varepsilon_m=2^{-m}$, applied successively from the finest scale to the coarsest one, as in \cite{ContiGarroniMueller2011}. 
{In Sections~\ref{sec:fvk} and~\ref{sec:nl} we use the scales $\varepsilon_m$ between a multiple of $M^{1/2}$, with $M$ the $L^2$ norm of the strain, and a fixed small number.}
The mollification itself is defined on all scales $m\in\mathbb Z$, starting at length scale zero.

We fix a radial $\omega\in C^\infty_c(B_{1/4};[0,\infty))$ with $\int\omega\dx=1$.
All constants in this section depend only on $\omega$.
We first show that
\begin{equation*}
 C_\omega:=\int_{\{\omega>0\}}\frac{|\nabla\omega|^2}{\omega}\dx<\infty .
\end{equation*}
 This follows easily from Glaeser's inequality $|\nabla\omega|^2\le2\|D^2\omega\|_\infty\,\omega$, which can be derived from Taylor's formula, $0\le\omega(x-t\nabla\omega(x))\le\omega(x)-t|\nabla\omega(x)|^2+\frac{t^2}2\|D^2\omega\|_\infty|\nabla\omega(x)|^2$, with $t=1/\|D^2\omega\|_\infty$.

 For $m\in\mathbb Z$ let $\varepsilon_m:=2^{-m}$, $\omega_m(x):=4^m\omega(2^mx)$,
\begin{equation*}
 \Omega_m:=\omega_m*\omega_{m+1}*\omega_{m+2}*\cdots \in C^\infty_c(B_{\varepsilon_m/2}),\qquad u_m:=P_mu:=\Omega_m*u.
\end{equation*}
The factors $\omega_n$, $n\ge m$, are probability densities supported in $B_{\varepsilon_n/4}$, and $\sum_{n\ge m}\varepsilon_n/4=\varepsilon_m/2$, so the infinite convolution is a well-defined probability measure, and $\Omega_m=\omega_m*\Omega_{m+1}$ is smooth. We use:
\begin{itemize}
\item[(K1)] $\Omega_m$ is radial, $\int \Omega_m\dx=1$, $\supp \Omega_m\subset B_{\varepsilon_m/2}$, and $u_m=\omega_m*u_{m+1}$. In particular $P_m\phi$ on a set $Y$ depends only on $\phi$ on $Y+B_{\varepsilon_m/2}$.
\item[(K2)] For $k=0,1$, $\|D^k\Omega_m\|_1\le\|D^k\omega\|_1\varepsilon_m^{-k}$ and $\|D^k\Omega_m\|_\infty\le\|D^k\omega\|_\infty\varepsilon_m^{-2-k}$, since $D^k\Omega_m=D^k\omega_m*\Omega_{m+1}$.
\end{itemize}
We use two notions of local variance, which play different roles. The first measures the oscillation removed by one mollification step, and enters only through exact identities of that step. The second measures the oscillation seen by the cumulative kernel $\Omega_m$, and enters through pointwise bounds on derivatives of $\Omega_m$-averages. For one mollification step and a vector-valued $\phi\in L^2_{\rm loc}(\R^2)$,
\begin{equation*}
 \Varw_n\phi(x):=\int\omega_n(x-y)\,|\phi(y)-\omega_n*\phi(x)|^2\dy ,
\end{equation*}
the variance of $\phi$ under the measure $\omega_n(x-\cdot)\dy$. For $\phi\in L^2(\R^2)$, $\int\Varw_n\phi\dx=\|\phi\|^2_2-\|\omega_n*\phi\|^2_2$, and for $\phi\in W^{1,2}(\R^2)$, by Lemma \ref{lemma:loc}\ref{lemma:loc:b} below,
\begin{equation}\label{eq:poincare}
 \int\Varw_n\phi\dx\le\tfrac1{16}\varepsilon_n^2\|\nabla \phi\|^2_2 .
\end{equation}
On balls, for a vector-valued $\phi\in L^2_{\rm loc}(\R^2)$,
and writing $\phi_B$ for the average over $B$,
\begin{equation*}
 \VarB_m\phi(x):=\fint_{B_{\varepsilon_m/2}(x)}\big|\phi-\phi_{B_{\varepsilon_m/2}(x)}\big|^2\dy ,
\end{equation*}
the variance of $\phi$ under the uniform measure on $B_{\varepsilon_m/2}(x)$. For $u:\R^2\to\R^d$, $\VarB_m(Du)$ is the mean square oscillation of $Du$ on the scale $\varepsilon_m$. We also use
\begin{equation*}
 \mathrm{Cov}_m(u):=P_m(Du^TDu)-Du_m^TDu_m ,
\end{equation*}
the covariance of $Du$ under $\Omega_m(x-\cdot)\dy$, i.e.\ the commutator of $P_m$ with the quadratic map $Du\mapsto Du^TDu$ (see Section \ref{sec:charge}).

Neither variance can replace the other. The identities for one step need the step kernel $\omega_n$ as weight: the charge created by a step is a covariance (Lemma \ref{lemma:charge}), and the bending it removes is $\int\Varw_n(D^2u_{n+1})\dx$ (Lemma \ref{lemma:defect}). The pointwise bounds of Lemma \ref{lemma:amp} need a weight that dominates $\nabla\Omega_m$. The uniform kernel of $\VarB_m$ does this, by {(K1) and (K2)}.

\begin{lemma}[Hessian amplitude and variance]\label{lemma:amp}
For $u\in W^{1,2}_{\rm loc}(\R^2;\R^d)$,
\begin{enumerate}
\item\label{lemma:amp:a} $\varepsilon_m^2|D^2u_m|^2\le {C}\,\VarB_m(Du)$;
\item\label{lemma:amp:b} $|\mathrm{Cov}_m(u)|\le {C}\,\VarB_m(Du)$;
\item\label{lemma:amp:c} $|D\mathrm{Cov}_m(u)|\le C\varepsilon_m^{-1}\VarB_m(Du)$.
\end{enumerate}
\end{lemma}
\begin{proof}
Fix $x$, and let $B:=B_{\varepsilon_m/2}(x)$ and $A:=Du_m(x)$, the mean of $Du$ under $\Omega_m(x-\cdot)$. {By (K1) and (K2), $|D^k\Omega_m(x-\cdot)|\le\|D^k\omega\|_\infty\varepsilon_m^{-2-k}\mathbf 1_B$ for $k=0,1$. Since $|B|=\frac\pi4\varepsilon_m^2$, for every measurable $f\ge0$
\begin{equation}\label{eq:kernelball}
 \int|D^k\Omega_m(x-y)|\,f(y)\dy\le C\varepsilon_m^{-k}\fint_Bf\dy,\qquad k=0,1.
\end{equation}}

\ref{lemma:amp:a} Since $\int\nabla \Omega_m\dx=0$,
\begin{equation*}
 D^2u_m(x)=\int\nabla \Omega_m(x-y)\otimes\big(Du(y)-(Du)_B\big)\dy ,
\end{equation*}
and the claim follows from {\eqref{eq:kernelball}} and Jensen's inequality.

\ref{lemma:amp:b} The entries of the covariance are
\begin{equation*}
 \mathrm{Cov}_m(x)_{ij}=\int \Omega_m(x-y)\big(\partial_iu(y)-A_i\big)\cdot\big(\partial_ju(y)-A_j\big)\dy .
\end{equation*}
Since $A$ is the mean, $|\mathrm{Cov}_m(x)|\le\int \Omega_m(x-y)|Du(y)-A|^2\dy\le\int \Omega_m(x-y)|Du(y)-(Du)_B|^2\dy$, and this is at most $C\,\VarB_m(Du)(x)$ by \eqref{eq:kernelball}.

\ref{lemma:amp:c} When we differentiate, the terms where the derivative falls on $A$ vanish, because $\int \Omega_m(x-y)(Du(y)-A)\dy=0$. Hence
\begin{equation*}
 \partial_k\mathrm{Cov}_m(x)_{ij}=\int\partial_k\Omega_m(x-y)\big(\partial_iu(y)-A_i\big)\cdot\big(\partial_ju(y)-A_j\big)\dy .
\end{equation*}
{By \eqref{eq:kernelball}, $|D\mathrm{Cov}_m(x)|\le C\varepsilon_m^{-1}\fint_B|Du-A|^2\dy\le C\varepsilon_m^{-1}\big(\VarB_m(Du)(x)+|(Du)_B-A|^2\big)$. Finally, by Jensen's inequality and \eqref{eq:kernelball}, $|(Du)_B-A|^2\le\int \Omega_m(x-y)|Du(y)-(Du)_B|^2\dy\le C\,\VarB_m(Du)(x)$.}
\end{proof}

\begin{lemma}[{Mollified functions}]\label{lemma:loc}\leavevmode
\begin{enumerate}
\item\label{lemma:loc:a} {For $\phi\in L^2_{\rm loc}(\R^2)$, $|P_m\phi|^2\le P_m|\phi|^2$. In particular, $\|P_m\phi\|_2\le\|\phi\|_2$ for $\phi\in L^2(\R^2)$.}
\item\label{lemma:loc:b} {For $\phi\in W^{1,2}(\R^2)$,
\begin{equation*}
 \int_{\R^2}\int\omega_m(x-y)\,|\phi(y)-\phi(x)|^2\dy\dx\le\frac1{16}\varepsilon_m^2\int_{\R^2}|\nabla \phi|^2\dx ;
\end{equation*}
the same bound holds for $\|\phi-\omega_m*\phi\|_2^2$ and for $\int_{\R^2}\Varw_m\phi\dx$.}
\end{enumerate}
\end{lemma}
\begin{proof}
\ref{lemma:loc:a} Jensen and Fubini.
\ref{lemma:loc:b} $|\phi(x)-\phi(x-z)|\le|z|\int_0^1|\nabla \phi(x-tz)|\dt$ with $|z|\le\varepsilon_m/4$. Then use Jensen and Fubini. For the last claim, both $|\phi(x)-\omega_m*\phi(x)|^2$ and $\Varw_m\phi(x)$ are bounded by $\int\omega_m(x-y)|\phi(y)-\phi(x)|^2\dy$: the first by Jensen, the second because the variance is the second moment about $\phi(x)$ minus the squared bias $|\phi(x)-\omega_m*\phi(x)|^2$.
\end{proof}

\subsection{Gaussian curvature created by mollification}\label{sec:charge}
For $F\in W^{2,2}_{\rm loc}(\R^2)$ and $n\in\mathbb Z$ we write $F_n:=P_nF$, and define the \emph{created charge}
\begin{equation*}
 \mathcal Q_n(F):=\det P_nD^2F-P_n\det D^2F .
\end{equation*}
The name comes from the language of vortices and dislocations, 
in which the Jacobian of a map is its charge density. For vortices in the Ginzburg--Landau model the energy controls the Jacobian in a weak norm, and in the limit it concentrates on point charges \cite{JerrardSoner2002,AlbertiBaldoOrlandi2005}. Here the charge density is $\det D^2F$, the Jacobian of $\nabla F$, i.e.\ the (linearized) Gaussian curvature. For plates it is the Gaussian curvature, the Jacobian of the Gauss map. Smoothing a fold or a small vertex of a nearly isometric sheet creates such curvature.

Equivalently, $\mathcal Q_n(F)$ is the commutator of the mollification with the determinant, just as $\mathrm{Cov}_m(u)$ is the commutator with $Du\mapsto Du^TDu$. For quadratic nonlinearities such commutators are controlled through an exact identity for one mollification step, which expresses them as local covariances. This is the device of \cite{ConstantinETiti} for $u\otimes u$, of \cite{ContiDeLellisSzekelyhidi} for $Du^TDu$, and of \cite{LewickaPakzad} for the very weak Hessian determinant. There, H\"older or Besov regularity above a threshold makes the commutator small at a single scale. At the critical regularity $W^{2,2}$ it is not small at any single scale, and what we control is its sum over all dyadic scales (Theorem \ref{thm:createdcharge}). For the covariance we control a weighted sum of squares over the scales (Lemma \ref{lemma:secondmoments}).

Since $\det$ is a quadratic form, the charge created by one mollification step is a covariance. For $G,H\in W^{2,2}_{\rm loc}(\R^2)$ and $n\in\mathbb Z$ write $G^{(n)}:=\omega_n*G$ and
\begin{equation*}
 \mathcal Q'_n(G,H):=\tfrac12\cof D^2G^{(n)}:D^2H^{(n)}-\omega_n*\big(\tfrac12\cof D^2G:D^2H\big),
\end{equation*}
a symmetric bilinear form ($\cof X:Y=\cof Y:X$ for $2\times2$ matrices) with $\mathcal Q'_n(G,G)=\det D^2G^{(n)}-\omega_n*\det D^2G$.

For $F\in W^{2,2}(\R^2)$ let
\begin{equation*}
 \delta_m:=\|D^2F_{m+1}\|^2_2-\|D^2F_m\|^2_2=\int\Varw_m(D^2F_{m+1})\dx\ \ge0 ,
\end{equation*}
the decrease of the bending in the $m$-th mollification step. We call $\delta_m$ the defect of this step. The defects telescope:
  $\sum_{n=m}^{N-1}\delta_n=\|D^2F_N\|_2^2-\|D^2F_m\|_2^2\le\|D^2F\|_2^2$ for $m<N$.

  \begin{lemma}[One mollification step]\label{lemma:charge}
Let $G,H\in W^{2,2}_{\rm loc}(\R^2)$.
\begin{enumerate}
\item\label{lemma:charge:a} For $x\in\R^2$,
\begin{equation*}
 \mathcal Q'_n(G,H)(x)=-\frac12\int\omega_n(x-y)\,\cof\big(D^2G(y)-D^2G^{(n)}(x)\big):\big(D^2H(y)-D^2H^{(n)}(x)\big)\dy ,
\end{equation*}
hence
\begin{equation*}
 |\mathcal Q'_n(G,H)|\le\tfrac12\big(\Varw_n(D^2G)\big)^{1/2}\big(\Varw_n(D^2H)\big)^{1/2} .
\end{equation*}
In particular $|\mathcal Q'_n(G,G)|\le\frac12\Varw_n(D^2G)$.
\item\label{lemma:charge:b} $2\mathcal Q'_n(G,H)=\mathrm{div}\,W_n(G,H)$ in $\mathcal D'(\R^2)$, where
\begin{equation*}
 W_n(G,H)(x):=-\int\omega_n(x-y)\,\cof\big(D^2G(y)-D^2G^{(n)}(x)\big)\big(\nabla H(y)-\nabla H^{(n)}(x)\big)\dy ,
\end{equation*}
so that $|W_n(G,H)|\le\big(\Varw_n(D^2G)\big)^{1/2}\big(\Varw_n(\nabla H)\big)^{1/2}$.
\item\label{lemma:charge:c} If $F\in W^{2,2}(\R^2)$, then $\mathcal Q_m(F)=\sum_{n\ge m}P_{[m,n)}\mathcal Q'_n(F_{n+1},F_{n+1})$, the series converging in $L^1$, where $P_{[m,n)}$ is the convolution with $\omega_m*\cdots*\omega_{n-1}$ ($P_{[m,m)}=\mathrm{Id}$).
\end{enumerate}
\end{lemma}
\begin{proof}
\ref{lemma:charge:a} Since $\cof$ is linear on $2\times2$ matrices, for any $X,Y,X',Y'$
\begin{equation*}
 \tfrac12\cof(X+Y):(X'+Y')=\tfrac12\cof X:X'+\tfrac12\cof X:Y'+\tfrac12\cof Y:X'+\tfrac12\cof Y:Y' .
\end{equation*}
Fix $x$ and apply this with $X:=D^2G^{(n)}(x)$, $Y:=D^2G(y)-X$, $X':=D^2H^{(n)}(x)$ and $Y':=D^2H(y)-X'$. Multiply by $\omega_n(x-y)$ and integrate in $y$. Since $\int\omega_n\dx=1$, and $X$, $X'$ are the means of $D^2G(y)$, $D^2H(y)$ under the measure $\omega_n(x-y)\dy$, the two mixed terms vanish. The left-hand side becomes $\omega_n*(\frac12\cof D^2G:D^2H)(x)$, and the first term on the right becomes $\frac12\cof D^2G^{(n)}(x):D^2H^{(n)}(x)$. The last term yields minus the right-hand side of the claimed identity. The bounds follow from $|\cof Y:Y'|\le|Y|\,|Y'|$ and Cauchy--Schwarz.

\ref{lemma:charge:b}
The rows of $\cof D^2G$ are divergence free, so $\cof D^2G:D^2H=\mathrm{div}(\cof D^2G\,\nabla H)$, and likewise for $G^{(n)},H^{(n)}$. Hence $2\mathcal Q'_n(G,H)=\mathrm{div}\big(\cof D^2G^{(n)}\nabla H^{(n)}-\omega_n*(\cof D^2G\,\nabla H)\big)$, and the vector field in brackets equals $W_n(G,H)$: expand the product in the definition of $W_n$ and use $\int\omega_n(x-y)(D^2G(y)-D^2G^{(n)}(x))\dy=0$ and the same for $\nabla H$. The bound follows from Cauchy--Schwarz and $|\cof A\,v|\le|A||v|$.

\ref{lemma:charge:c} Since $F_n=\omega_n*F_{n+1}$, $\det D^2F_n=\omega_n*\det D^2F_{n+1}+\mathcal Q'_n(F_{n+1},F_{n+1})$, and by induction
on $N$ we obtain
\begin{equation*}
\det D^2F_m=P_{[m,N)}\det D^2F_N+\sum_{n=m}^{N-1}P_{[m,n)}\mathcal Q'_n(F_{n+1},F_{n+1}).
\end{equation*}
As $N\to\infty$, $D^2F_N\to D^2F$ in $L^2$, so $\det D^2F_N\to\det D^2F$ in $L^1$, and $P_{[m,N)}\det D^2F_N-P_m\det D^2F=P_{[m,N)}(\det D^2F_N-P_N\det D^2F)\to0$ in $L^1$. 
The series converges absolutely, since $\|\mathcal Q'_n(F_{n+1},F_{n+1})\|_1\le\frac12\delta_n$ by \ref{lemma:charge:a}, and the defects telescope.
\end{proof}

Summability of the defects $\delta_m$ allows us to control the effect of mollification quantitatively.

\begin{lemma}[Defects]\label{lemma:defect}
For $F\in W^{2,2}(\R^2)$ and $m\in\mathbb Z$:
\begin{enumerate}
\item\label{lemma:defect:a} $\sum_{m\in\mathbb Z}\delta_m=\|D^2F\|^2_2$;
\item\label{lemma:defect:b} $\varepsilon_m^2\|D^3F_m\|^2_2\le C_\omega\delta_m$;
\item\label{lemma:defect:c} $\|D^2F_{m+1}-D^2F_m\|^2_2\le\frac14C_\omega\,\delta_{m+1}$;
\item\label{lemma:defect:d} $\|\nabla F_{m+1}-\nabla F_m\|^2_2\le\frac1{256}C_\omega\,\varepsilon_m^2\,\delta_{m+1}$.
\end{enumerate}
\end{lemma}
\begin{proof}
\ref{lemma:defect:a} 
By the telescoping identity, the
sum from $-N$ to $N-1$ is $\|D^2F_N\|_2^2-\|D^2F_{-N}\|_2^2$. As $N\to\infty$, $D^2F_N\to D^2F$ in $L^2$, and $\|P_{-N}\phi\|_2\to0$ for $\phi\in L^2$. This holds for $\phi\in C_c$ since $\|\Omega_{-N}\|_2\to0$, and in general since $P_{-N}$ is a contraction (Lemma~\ref{lemma:loc}\ref{lemma:loc:a}).

\ref{lemma:defect:b} Let $A:=D^2F_{m+1}$. Since $\int\nabla\omega_m\dx=0$,
\begin{equation*}
 D^3F_m(x)=(\nabla\omega_m*A)(x)=\int\nabla\omega_m(x-y)\big(A(y)-\omega_m*A(x)\big)\dy .
\end{equation*}
By Cauchy--Schwarz and $\int|\nabla\omega_m|^2/\omega_m\dx=4^mC_\omega$, we obtain $\varepsilon_m^2|D^3F_m|^2\le C_\omega\Varw_m(A)$. Integrate. 

\ref{lemma:defect:c} Since $D^2F_m=\omega_m*D^2F_{m+1}$, Lemma \ref{lemma:loc}\ref{lemma:loc:b} with $\phi:=D^2F_{m+1}$ bounds the left-hand side by $\frac1{16}\varepsilon_m^2\|D^3F_{m+1}\|_2^2$. By \ref{lemma:defect:b} for $m+1$, $\varepsilon_m^2\|D^3F_{m+1}\|_2^2=4\varepsilon_{m+1}^2\|D^3F_{m+1}\|_2^2\le4C_\omega\delta_{m+1}$.

\ref{lemma:defect:d} Let $\phi:=\nabla F_{m+1}$. By Taylor's formula, $\phi(x-z)=\phi(x)-D\phi(x)z+\int_0^1(1-t)D^2\phi(x-tz)[z,z]\dt$. Multiply by $\omega_m(z)$ and integrate in $z$. The linear term drops out because $\omega_m$ is even, so $\int\omega_m(z)z\dz=0$. Hence $\phi(x)-\omega_m*\phi(x)=-\int\omega_m(z)\int_0^1(1-t)D^2\phi(x-tz)[z,z]\dt\dz$, and $\|\phi-\omega_m*\phi\|_2\le\frac12(\frac{\varepsilon_m}4)^2\|D^3F_{m+1}\|_2$. Use \ref{lemma:defect:b} for $m+1$.
\end{proof}

\begin{theorem}[The created charge, summed over all scales]\label{thm:createdcharge}
Let $F\in W^{2,2}(\R^2)$. Then
\begin{equation*}
 \sum_{m\in\mathbb Z}\|\mathcal Q_m(F)\|_{L^1(\R^2)}\le C\,\|D^2F\|^2_{L^2(\R^2)} .
\end{equation*}
\end{theorem}
The mechanism is based on the sum in Lemma~\ref{lemma:defect}\ref{lemma:defect:a},
as described in Section~\ref{subsectionsketch}.
In the proof, the charge created in a finer step $n>m$ is split into two parts: the part which involves the low frequencies $F_m$ is small because $F_m$ is smooth on the scale $\varepsilon_m$, and the remaining part is a divergence (Lemma \ref{lemma:charge}\ref{lemma:charge:b}).
\begin{proof}
Fix $m\in\mathbb Z$ and $\psi_m\in L^\infty(\R^2)$ with $\|\psi_m\|_\infty\le1$, and for $n\ge m$ let $\Psi_n:=P_{[m,n)}\psi_m$, so $|\Psi_n|\le1$. For $n>m$ the convolution $P_{[m,n)}$ contains the factor $\omega_m$, so $\Psi_n=\omega_m*P_{[m+1,n)}\psi_m$ is smooth, with
\begin{equation*}
 |\nabla\Psi_n|\le\|\nabla\omega_m\|_1=\|\nabla\omega\|_1\,\varepsilon_m^{-1}\qquad(n>m).
\end{equation*}
By Lemma \ref{lemma:charge}\ref{lemma:charge:c} and since the kernels are even,
\begin{equation*}
 \int\psi_m\mathcal Q_m(F)\dx=\int\psi_m\,\mathcal Q'_m(F_{m+1},F_{m+1})\dx+\sum_{n>m}\int\Psi_n\,\mathcal Q'_n(F_{n+1},F_{n+1})\dx .
\end{equation*}
By Lemma \ref{lemma:charge}\ref{lemma:charge:a}, the first term is bounded by $\frac12\int\Varw_m(D^2F_{m+1})\dx=\frac12\delta_m$
(we recall the notation $\delta_n=\int\Varw_n(D^2F_{n+1})\dx$).
 We fix $n>m$ and split off the low-frequency part of $F_{n+1}$ in one argument: with $H:=F_{n+1}-F_m$, by bilinearity
\begin{equation*}
 \mathcal Q'_n(F_{n+1},F_{n+1})=\mathcal Q'_n(F_{n+1},F_m)+\mathcal Q'_n(F_{n+1},H) .
\end{equation*}
\begin{itemize}
\item[(a)] By Lemma \ref{lemma:charge}\ref{lemma:charge:a}, Cauchy--Schwarz, \eqref{eq:poincare} applied to $D^2F_m$, and Lemma \ref{lemma:defect}\ref{lemma:defect:b},
\begin{equation*}
 \begin{split}
 \Big|\int\Psi_n\mathcal Q'_n(F_{n+1},F_m)\dx\Big|&\le\frac12\delta_n^{1/2}\Big(\int\Varw_n(D^2F_m)\dx\Big)^{1/2}\\
 &\le\frac12\delta_n^{1/2}\frac14\varepsilon_n\|D^3F_m\|_2\le\frac{\sqrt{C_\omega}}8\,2^{m-n}\delta_n^{1/2}\delta_m^{1/2} .
 \end{split}
\end{equation*}
\item[(b)] The vector field $W_n(F_{n+1},H)$ of Lemma \ref{lemma:charge}\ref{lemma:charge:b} is in $L^1$, so its divergence may be tested with $\Psi_n\in C^1_b$. By Lemma \ref{lemma:charge}\ref{lemma:charge:b}, Cauchy--Schwarz and \eqref{eq:poincare} applied to $\nabla H$,
\begin{equation*}
 \begin{split}
 \Big|\int\Psi_n\mathcal Q'_n(F_{n+1},H)\dx\Big|&=\frac12\Big|\int\nabla\Psi_n\cdot W_n(F_{n+1},H)\dx\Big|\\
 &\le\frac{\|\nabla\omega\|_1\,\varepsilon_n}{8\varepsilon_m}\,\delta_n^{1/2}\|D^2H\|_2=\frac{\|\nabla\omega\|_1}8\,2^{m-n}\delta_n^{1/2}\|D^2H\|_2 .
 \end{split}
\end{equation*}
\end{itemize}
Derivatives of the test function enter in part (b), where its regularity comes from the kernel $\omega_m$ and not from $\psi_m$. In both terms the decay in $n-m$ comes from the factor $\varepsilon_n$ in \eqref{eq:poincare}. With $\beta_\ell:=\|D^2F_{\ell+1}-D^2F_\ell\|_2$ we have $\|D^2(F_{n+1}-F_m)\|_2\le\sum_{\ell=m}^n\beta_\ell$, so that, using $xy\le\frac12(x^2+y^2)$ and summing over $n>m$,
\begin{equation*}
 \Big|\int\psi_m\mathcal Q_m(F)\dx\Big|\le\frac12\delta_m+\sum_{n>m}2^{m-n}\Big[\frac{\sqrt{C_\omega}}{16}(\delta_n+\delta_m)+\frac{\|\nabla\omega\|_1}{16}\sum_{\ell=m}^n(\delta_n+\beta_\ell^2)\Big] .
\end{equation*}
The supremum over $\psi_m$ is $\|\mathcal Q_m(F)\|_1$, attained for $\psi_m:=\mathrm{sign}\,\mathcal Q_m(F)$. We sum over $m\in\mathbb Z$ and exchange the order of summation. The sums over $n>m$ are bounded by the sums over $n\ge m$, and $\sum_{n\ge m}2^{m-n}=2$, $\sum_{n\ge m}(n-m+1)2^{m-n}=\sum_{k\ge0}\sum_{j\ge k}2^{-j}=4$, and $\sum_{m\le \ell}\sum_{n\ge \ell}2^{m-n}=4$ for every $\ell$. Hence
\begin{equation*}
 \begin{split}
 \sum_{m\in\mathbb Z}\|\mathcal Q_m(F)\|_1&\le\Big(\frac12+\frac{\sqrt{C_\omega}}4+\frac{\|\nabla\omega\|_1}4\Big)\sum_{m\in\mathbb Z}\delta_m+\frac{\|\nabla\omega\|_1}4\sum_{\ell\in\mathbb Z}\beta_\ell^2\\
 &\le\Big(\frac12+\frac{\sqrt{C_\omega}}4+\|\nabla\omega\|_1\Big(\frac14+\frac{C_\omega}{16}\Big)\Big)\|D^2F\|^2_2
 \end{split}
\end{equation*}
by Lemma \ref{lemma:defect}\ref{lemma:defect:a} and \ref{lemma:defect:c}.
\end{proof}

\newcommand{\tildeM}{L}
\subsection{Second moments of the local variance}\label{sec:secondmoments}
For plates we also need the local variance of $Du$ itself. Its first moments $\sum_m\varepsilon_m^{-2}\int\VarB_m(Du)\dx$ are not bounded by the bending, since a smooth field has $\VarB_m(Du)\approx\varepsilon_m^2|D^2u|^2$ on every scale. Its second moments are, because large variance is rare.
\begin{lemma}[Second moments]\label{lemma:secondmoments}
Let $u\in W^{2,2}(\R^2;\R^d)$, let $m_*\in\mathbb Z$, $\tildeM\ge0$, and assume $\fint_{B_{\varepsilon_m/2}(x)}|Du|^2\dy\le\tildeM^2$ for all $x\in\R^2$ and $m\le m_*$. Then $\VarB_m(Du)\le\tildeM^2$ for $m\le m_*$, and
\begin{equation*}
 \sum_{m\le m_*}\varepsilon_m^{-2}\int_{\R^2}\VarB_m(Du)^2\dx\le C\tildeM^2\,\|D^2u\|^2_{L^2(\R^2)} .
\end{equation*}
\end{lemma}
The idea is to split $Du$ into frequency bands. The lowest band has small variance by Lemma~\ref{lemma:amp}, and the higher bands are summable by Lemma~\ref{lemma:defect}.
\begin{proof}
Fix $m\le m_*$ and $x$, and let $B:=B_{\varepsilon_m/2}(x)$, so that $\VarB_mf(x)=\fint_B|f-f_B|^2\dy$.
One immediately obtains $\VarB_m(Du)(x)\le\fint_B|Du|^2\dy\le\tildeM^2$. 

\proofstep{Bands.} For every integer $a\ge0$, $Du=Du_{m-a}+\sum_{\ell\ge m-a}(Du_{\ell+1}-Du_\ell)$ in $L^2(B)$.

\proofstep{Step 1: weighted convexity.} By Cauchy--Schwarz for $\sum_k(f_k-(f_k)_B)$,
\begin{equation*}
 \VarB_m\Big(\sum_kf_k\Big)(x)\le\sum_k\frac1{w_k}\VarB_mf_k(x)\qquad\text{whenever }w_k>0,\ \sum_kw_k\le1 .
\end{equation*}
We use the weight $\frac12$ for $Du_{m-a}$, and for the terms $Du_{\ell+1}-Du_\ell$ we use
\begin{equation*}
 w_\ell:=\frac1{4(a+1)}\quad\text{if }m-a\le\ell\le m,\qquad w_\ell:=\frac14\,2^{m-\ell}\quad\text{if }\ell>m ,
\end{equation*}
so that the weights sum to $1$. 
For the lowest band, Lemma \ref{lemma:amp}\ref{lemma:amp:a} gives $\varepsilon_{m-a}^2|D^2u_{m-a}|^2\le C\,\VarB_{m-a}(Du)\le C\tildeM^2$, since $m-a\le m_*$. With $\VarB_mf(x)\le(\varepsilon_m/2)^2\sup_B|\nabla f|^2$, this implies $\VarB_m(Du_{m-a})(x)\le \Cvar4^{-a}\tildeM^2$, with $\Cvar\ge1$. Hence, with $v_\ell:=\VarB_m(Du_{\ell+1}-Du_\ell)(x)$,
\begin{equation}\label{eq:Vbands}
 \VarB_m(Du)(x)\le2\Cvar4^{-a}\tildeM^2+S_a(x),\qquad S_a:=\sum_{\ell\ge m-a}\frac{v_\ell}{w_\ell}.
\end{equation}

\proofstep{Step 2: summation over $a$.} Fix $x$ with $\VarB_m(Du)(x)>0$. Let $t:=\VarB_m(Du)(x)/(4\Cvar\tildeM^2)$, so that $0<t\le\frac14$. For every $a$ with $4^{-a}\le t$, \eqref{eq:Vbands} implies $S_a\ge \VarB_m(Du)-2\Cvar4^{-a}\tildeM^2\ge\frac12\VarB_m(Du)$. Let $a_0$ be the smallest such $a$. Then $a_0\ge1$ and $4^{-a_0}>t/4$, so
\begin{equation*}
 \sum_{a\ge0}4^{-a}S_a\ge\frac12\VarB_m(Du)\sum_{a\ge a_0}4^{-a}=\frac23\,4^{-a_0}\VarB_m(Du)\ge\frac t6\VarB_m(Du)=\frac{\VarB_m(Du)^2}{24\Cvar\tildeM^2} ,
\end{equation*}
so that for all $x$
\begin{equation*}
 \VarB_m(Du)^2\le24\Cvar\tildeM^2\sum_{a\ge0}4^{-a}S_a .
\end{equation*}

\proofstep{Step 3: integration.} By Poincar\'e's inequality on balls, $\int v_\ell\dx\le C\varepsilon_m^2\|D^2u_{\ell+1}-D^2u_\ell\|_2^2$, which we use for $\ell\le m$. For $\ell>m$ we use $\int v_\ell\dx\le\|Du_{\ell+1}-Du_\ell\|_2^2$. Since $\varepsilon_m^{-2}=4^{m-\ell}\varepsilon_\ell^{-2}$,
\begin{equation*}
 \varepsilon_m^{-2}\int S_a\dx\le C(a+1)\sum_{\ell=m-a}^m\|D^2u_{\ell+1}-D^2u_\ell\|_2^2+4\sum_{\ell>m}2^{m-\ell}\varepsilon_\ell^{-2}\|Du_{\ell+1}-Du_\ell\|_2^2 .
\end{equation*}
A band $\ell$ occurs in the first sum for $a+1$ values of $m$, and $\sum_{m<\ell}2^{m-\ell}\le1$. 
We insert this into Step 2 and sum over
$m\le m_*$. Since 
$\sum_{a\ge0} 4^{-a} (a+1)^2<\infty$,
\begin{equation*}\sum_{m\le m_*}\varepsilon_m^{-2}\int \VarB_m(Du)^2\dx\le C\tildeM^2\sum_\ell\big(\varepsilon_\ell^{-2}\|Du_{\ell+1}-Du_\ell\|_2^2+\|D^2u_{\ell+1}-D^2u_\ell\|_2^2\big).\end{equation*}
By Lemma \ref{lemma:defect}, applied to each component of $u$, the sum on the right is at most $C\|D^2u\|_2^2$.
\end{proof}

\section{The lobe functional}\label{sec:lobe}

\subsection{Definition and basic properties}
Let $d\in\{1,3\}$. We identify the gradient $Du=(\partial_1u,\partial_2u)$ of a map $u:\R^2\to\R^d$ with a vector in $\R^{2d}$, whose components we index by $\alpha,\beta\in\{1,\dots,2d\}$. The scalar product on $\R^{2d}$ is the Frobenius product.
Let $b\in C^\infty(\R^{2d};\R^{2d})$ be a vector field, and, for $X,Y\in \R^{2d}$,
\begin{equation*}
 S:=Db-Db^T,\qquad S(p)[X,Y]:=Y\cdot Db(p)X-X\cdot Db(p)Y=\sum_{\alpha,\beta}(\partial_\alpha b_\beta-\partial_\beta b_\alpha)(p)\,X_\alpha Y_\beta ,
\end{equation*}
an antisymmetric bilinear form depending on $p\in\R^{2d}$. For $d=1$, $S(p)[X,Y]=\zeta(p)\,(X_1Y_2-X_2Y_1)$ with $\zeta:=\mathrm{curl}\,b=\partial_1b_2-\partial_2b_1$. {For $u:\R^2\to\R^d$ of class $C^2$ on a neighbourhood of the circle $\partial B_2$, define
\begin{equation*}
 \Lambda(u):=\int_0^{2\pi}b\big(Du(2e^{i\theta})\big)\cdot\partial_\theta\big[Du(2e^{i\theta})\big]\dtheta ,
\end{equation*}
the line integral of $b$ along the loop $\theta\mapsto Du(2e^{i\theta})$. We call $\Lambda(u)$ the lobe functional. It involves $u$ only on $\partial B_2$, which lies outside the sheet. In particular, it is defined for the cones, which are singular only at the origin. The radius $2$ is chosen for convenience: any circle in $\{1<|x|<4\}$, where the extended competitors of Sections~\ref{sec:fvk} and~\ref{sec:nl} coincide with the cone, would do. We write $b(Du)\cdot D^2u:=\big(b(Du)\cdot\partial_1Du,\,b(Du)\cdot\partial_2Du\big)\in\R^2$: the scalar product acts on the components of $Du$, and the free index is the last derivative.}

\begin{lemma}\label{lemma:Lambda}
Let {$u:\R^2\to\R^d$ be $C^2$ on a neighbourhood of $\partial B_2$}, and $\Phi:=Du$.
\begin{enumerate}
\item\label{lemma:Lambda:a} Where $u$ is $C^3$,
\begin{equation}\label{eqSdivergence}
S(\Phi)[\partial_1\Phi,\partial_2\Phi]=\mathrm{curl}\big(b(\Phi)\cdot D\Phi\big);
\end{equation}
so, if $u$ is $C^3$ on a neighbourhood of {$\overline B_2$},
\begin{equation*}
 {\Lambda(u)=\int_{B_2}S(\Phi)[\partial_1\Phi,\partial_2\Phi]\dx,\qquad\text{and for }d=1\qquad\Lambda(u)=\int_{B_2}\zeta(\nabla u)\det D^2u\dx .}
\end{equation*}
\item\label{lemma:Lambda:cont} {If $u_k\to u$ in $C^2$ on a neighbourhood of $\partial B_2$, then $\Lambda(u_k)\to\Lambda(u)$.}
\end{enumerate}
\end{lemma}
\begin{proof}

\ref{lemma:Lambda:a} Since $b(\Phi)\cdot D\Phi=\sum_\alpha b_\alpha(\Phi)\nabla\Phi_\alpha$ and $\mathrm{curl}\,\nabla\Phi_\alpha=0$, the chain rule gives
\begin{equation*}
 \mathrm{curl}\big(b(\Phi)\cdot D\Phi\big)=\sum_\alpha\nabla\big(b_\alpha(\Phi)\big)\times\nabla\Phi_\alpha=\sum_{\alpha,\beta}\partial_\beta b_\alpha(\Phi)\big(\partial_1\Phi_\beta\,\partial_2\Phi_\alpha-\partial_2\Phi_\beta\,\partial_1\Phi_\alpha\big)=S(\Phi)[\partial_1\Phi,\partial_2\Phi].
\end{equation*}
{Let $V:=b(\Phi)\cdot D\Phi$, which is of class $C^1$ on a neighbourhood of $\overline B_2$. Since $2\,D\Phi(2e^{i\theta})\,e_\theta=\partial_\theta[\Phi(2e^{i\theta})]$, the lobe functional is the circulation of $V$ along $\partial B_2$, $\Lambda(u)=\int_{\partial B_2}V\cdot e_\theta\,\dd\calH^1$, and by Stokes' theorem it equals $\int_{B_2}\mathrm{curl}\,V\dx$.} For $d=1$, $\Phi=\nabla u$, $(\partial_1\Phi)_1(\partial_2\Phi)_2-(\partial_1\Phi)_2(\partial_2\Phi)_1=\det D^2u$.

\ref{lemma:Lambda:cont} {The integrand of $\Lambda$ is a continuous function of $Du$ and $D^2u$ on the circle $\partial B_2$.}
\end{proof}

\subsection{Non-planar cones have lobes}\label{sec:nonneutral}

The data enter only through the following fact: the relevant loop of the cone (the gradient loop in FvK, the loop of normals for plates) has a nonzero line integral against some smooth vector field. For plates the field can in addition be chosen so that its curl is radial near $S^2$. This is used only in Gauss' formula (Lemma \ref{lemma:gauss}). Figure~\ref{fig:loop} shows the gradient loop of an FvK cone.

In the language of Section~\ref{sec:charge}, {$\Lambda(u)$ is, for $u$ of class $C^3$, the charge inside $\partial B_2$, weighted by a function of the gradient: by Lemma~\ref{lemma:Lambda}\ref{lemma:Lambda:a}, $\Lambda(u)$ is the integral of $S(Du)[\partial_1Du,\partial_2Du]$ over $B_2$, which for $d=1$ is $\int_{B_2}\zeta(\nabla u)\det D^2u\dx$.} The cone carries no charge density: $\det D^2u_c=0$ away from the origin, and also as a distribution, since the signed area enclosed by $\gamma_c$ vanishes. Its weighted charge sits at the apex. {Since $Du_c$ is $0$-homogeneous, it traces the same loop on every circle $\partial B_r$, and the line integral
\begin{equation*}
 \lambda_c:=\int_0^{2\pi}b\big(Du_c(re^{i\theta})\big)\cdot\partial_\theta\big[Du_c(re^{i\theta})\big]\dtheta
\end{equation*}
does not depend on $r>0$. In particular, $\Lambda(u_c)=\lambda_c$. For $d=1$ this is the definition given in Section~\ref{subsectionsketch}, since $\nabla u_c(re^{i\theta})=\gamma_c(\theta)$.} The field $V:=b(Du_c)\cdot D^2u_c$ is homogeneous of degree $-1$, hence in $L^p_{\rm loc}$ for $p<2$, and {$\int V\times\nabla\eta\dx$ is the distributional curl of $V$ tested with $\eta$. For a radial $\eta\in C^1_c(\R^2)$, polar coordinates, $V\times e_\rho=-V\cdot e_\theta$ and $r\,Df(re^{i\theta})\,e_\theta=\partial_\theta[f(re^{i\theta})]$ for $f=Du_c$ give $\int V\times\nabla\eta\dx=-\lambda_c\int_0^\infty\partial_r\eta\dr=\lambda_c\eta(0)$.} Since $\mathrm{curl}\,V$ vanishes away from the origin (by \eqref{eqSdivergence}, which holds in the sense of distributions for $u$ of class $C^2$, and since $\partial_1Du_c$ and $\partial_2Du_c$ are parallel) and lies in $W^{-1,p}_{\rm loc}$, it is a multiple of $\delta_0$, and
\begin{equation*}
 \mathrm{curl}\big(b(Du_c)\cdot D^2u_c\big)=\lambda_c\,\delta_0\qquad\text{in }\mathcal D'(\R^2),
\end{equation*}
just as the distributional Jacobian of $x/|x|$ is $\pi\delta_0$. For $d=1$ and $b(y)=\frac12(-y_2,y_1)$, i.e.\ $\zeta\equiv1$, this is the signed area enclosed by $\gamma_c$ times $\delta_0$, which is $0$. The total charge of the cone vanishes: the cone is neutral. For plates the same holds with the loop of normals $\nu_c$ in place of $\gamma_c$.

In geometric terms, the d-cone is intrinsically flat: its metric is the Euclidean metric of the disk, also at the apex, since $\Gamma$ has length $2\pi$, and every intrinsic notion of Gaussian curvature vanishes. Extrinsically it is singular at the apex, where its Gauss map sweeps out the integer $2$-chain on $S^2$ bounded by $\nu_c$. This chain can be chosen with total area zero, which is the intrinsic flatness, but it is not the zero chain. Indeed, let $m:S^2\to\mathbb Z$ be the multiplicity of a chain bounded by $\nu_c$, which is defined almost everywhere and up to an additive constant. It is the analogue on the sphere of the winding number $m_c$ of Section~\ref{subsectionsketch}. By Stokes' theorem on $S^2$, for every $b_0\in C^\infty_c(\R^3;\R^3)$
\begin{equation*}
 \int_0^{2\pi}b_0(\nu_c)\cdot\nu_c'\dtheta=\int_{S^2}m(e)\,(\mathrm{curl}\,b_0)(e)\cdot e\,\dd\calH^2(e) ,
\end{equation*}
and the right-hand side vanishes if $m$ is constant, since $\mathrm{curl}\,b_0$ is divergence free. So the line integral vanishes for every $b_0$ if and only if $m$ is constant, and Lemma~\ref{lemma:nonneutral}\ref{lemma:nonneutral:b} below states that for non-planar cones it does not vanish for a suitable $b_0$. As for the gradient loop in Section~\ref{subsectionsketch}, we call the regions of $S^2$ on which $m$, normalized to total area zero, does not vanish the \emph{lobes} of the cone. The following lemma says that non-planar cones have lobes, and that a suitable weight tells them apart: it sees a point charge at the apex, although the cone is neutral. A map of class $W^{2,2}$ carries no point charges, so a competitor has to spread the weighted charge $\lambda_c$ over $B_1$ as Gaussian curvature.

\begin{lemma}\label{lemma:nonneutral}\leavevmode \begin{enumerate}
\item\label{lemma:nonneutral:a} (FvK.) Let $\varphi\in C^2(\R/2\pi\mathbb Z)$ and $\gamma_c(\theta):=\nabla u_c(e^{i\theta})=\varphi e_\rho+\varphi'e_\theta$. If $\kFvK=\varphi+\varphi''\not\equiv0$ (see Section~\ref{sec:fvkproblem}), there is $b\in C^\infty_c(\R^2;\R^2)$ with $\int_0^{2\pi}b(\gamma_c)\cdot\gamma_c'\dtheta\ne0$.
\item\label{lemma:nonneutral:b} (Plates.) Let $\Gamma\in C^2(\R/2\pi\mathbb Z;S^2)$ with $|\Gamma'|=1$, and let $\nu_c:=\Gamma\times\Gamma'$, the unit normal of the cone $u_c(x)=\rho\,\Gamma(\theta)$ along $\partial B_1$. If $\kappa_g\not\equiv0$, there is $b_0\in C^\infty_c(\R^3;\R^3)$ with $\int_0^{2\pi}b_0(\nu_c)\cdot \nu_c'\dtheta\ne0$ and, in addition, $(\mathrm{curl}\,b_0)(e)\parallel e$ for $\frac12\le|e|\le3$.
\end{enumerate}
\end{lemma}
Part~\ref{lemma:nonneutral:a} is equivalent to  \cite[Lemma~4.2]{OlbermannBVP}.
We give a short self-contained proof, which does not use~\eqref{eq:dcone}, and which extends to the nonlinear case of part~\ref{lemma:nonneutral:b}.

If $\int b(\gamma)\cdot\gamma'\dtheta=0$ for every $b$, then the passages of the loop through each point have to cancel. We show that, up to countably many points, all passages through the same point have the same velocity, so they cannot cancel {(Step~1). The field of Figure~\ref{fig:loop}(b) then has a positive line integral (Step~2). For plates, Step~3 makes the curl radial.}
\begin{proof}
Let $\gamma:=\gamma_c$ and $Y:=\R^2$ in \ref{lemma:nonneutral:a}, $\gamma:=\nu_c$ and $Y:=\R^3$ in \ref{lemma:nonneutral:b}. Then $\gamma'=\kFvK\,e_\theta$ in \ref{lemma:nonneutral:a}, and $\gamma'=-\kappa_g\Gamma'$ in \ref{lemma:nonneutral:b}, since $|\Gamma|=|\Gamma'|=1$ implies $\Gamma''=-\Gamma+\kappa_g\nu_c$ and $\nu_c'=\Gamma\times\Gamma''$. So $\Theta_+:=\{\theta:\gamma'(\theta)\ne0\}$ equals $\{\kFvK\ne0\}$, resp.\ $\{\kappa_g\ne0\}$, and is open and nonempty. Since $b(\gamma)\cdot\gamma'=0$ off $\Theta_+$, only passages through $\Theta_+$ matter. We use two elementary facts:
\begin{itemize}
\item[(D1)] a subset of $\R$ or $\R^2$ has at most countably many isolated points;
\item[(D2)] if $\theta_0\ne\theta_1$ are in $\Theta_+$, $\gamma(\theta_0)=\gamma(\theta_1)$ and $\gamma'(\theta_0)\not\parallel\gamma'(\theta_1)$, then $(\theta_0,\theta_1)$ is an isolated point of $\{(t,t'):\gamma(t)=\gamma(t')\}$, since $\gamma(\theta_0+\tau)-\gamma(\theta_1+\tau')=\tau\gamma'(\theta_0)-\tau'\gamma'(\theta_1)+o(|\tau|+|\tau'|)$.
\end{itemize}

\proofstep{Step 1: two passages through the same point have the same velocity, up to countably many values of $\theta$.} We show that there is a countable set $E$ such that, if $\theta_0\in\Theta_+\setminus E$, $\theta_1\in\Theta_+$ and $\gamma(\theta_1)=\gamma(\theta_0)$, then $\gamma'(\theta_1)=\gamma'(\theta_0)$. Let $E_1$ be the set of first components $\theta_0$ of the pairs $(\theta_0,\theta_1)$ in (D2). It is countable by (D1) and (D2). It remains to treat pairs 
$\theta_0\ne\theta_1$ in $\Theta_+$ with $\gamma(\theta_0)=\gamma(\theta_1)=:q$ and $\gamma'(\theta_0)\parallel\gamma'(\theta_1)$. 
Separating the two cases, we next obtain a countable set $E_2$ containing all such $\theta_0$ with $\gamma'(\theta_1)\ne\gamma'(\theta_0)$, so that with $E:=E_1\cup E_2$ we conclude Step 1.

\ref{lemma:nonneutral:a} Here $e_\theta(\theta_1)=\pm e_\theta(\theta_0)$, and $\theta_1\ne\theta_0$, so $\theta_1=\theta_0+\pi$ and $\theta_0$ is a zero of $\xi(\theta):=\gamma(\theta+\pi)-\gamma(\theta)$. If this zero is not isolated, then $\xi'(\theta_0)=0$, i.e.\ $\gamma'(\theta_0+\pi)=\gamma'(\theta_0)$. So $E_2$ can be taken as the set of isolated zeros of $\xi$, which is countable by (D1).

\ref{lemma:nonneutral:b} Since $q=\Gamma\times\Gamma'$ at both passages, $(\Gamma(\theta_i),\Gamma'(\theta_i))$ is an orthonormal basis of $q^\perp$ and $\Gamma(\theta_i)=\Gamma'(\theta_i)\times q$. Since $\nu_c'(\theta_i)$ is a nonzero multiple of $\Gamma'(\theta_i)$, $\Gamma'(\theta_1)=s\Gamma'(\theta_0)$ with $s=\pm1$, hence $\Gamma(\theta_1)=s\Gamma(\theta_0)$. So $(\theta_0,\theta_1)$ is a zero of $\xi_s(t,t'):=\big(\Gamma(t')-s\Gamma(t),\Gamma'(t')-s\Gamma'(t)\big)$ off the diagonal. Suppose it is not isolated, and let $(t_k,t_k')\to(\theta_0,\theta_1)$ be other zeros of $\xi_s$, $\tau_k:=t_k-\theta_0$, $\tau_k':=t_k'-\theta_1$. From the first component of $\xi_s$ we obtain $\tau_k'\Gamma'(\theta_1)-s\tau_k\Gamma'(\theta_0)=s(\tau_k'-\tau_k)\Gamma'(\theta_0)=o(|\tau_k|+|\tau_k'|)$, so $\tau_k'=\tau_k+o(|\tau_k|)$ and $\tau_k\ne0$ for large $k$. The second component then yields $\tau_k'\Gamma''(\theta_1)-s\tau_k\Gamma''(\theta_0)=o(|\tau_k|)$, i.e.\ $\Gamma''(\theta_1)=s\Gamma''(\theta_0)$. Hence
\begin{align*}
 \kappa_g(\theta_1)&=\Gamma''(\theta_1)\cdot\big(\Gamma(\theta_1)\times\Gamma'(\theta_1)\big)=s\,\kappa_g(\theta_0),\\
 \nu_c'(\theta_1)&=-\kappa_g(\theta_1)\Gamma'(\theta_1)=-s^2\kappa_g(\theta_0)\Gamma'(\theta_0)=\nu_c'(\theta_0).
\end{align*}
For $s=-1$ the frame $(\Gamma,\Gamma')$ and $\kappa_g$ both change sign between the two passages, and the velocity of $\nu_c$ is the same. So $E_2$ can be taken as the set of first components of the isolated zeros of $\xi_{+1}$ and $\xi_{-1}$ off the diagonal, which is countable by (D1).

\proofstep{Step 2: conclusion.} Fix $\theta_0\in \Theta_+$, let $v:=\gamma'(\theta_0)\ne0$, and choose $\delta\in(0,\pi)$ with $v\cdot\gamma'\ge\frac12|v|^2$ on $I:=[\theta_0-\delta,\theta_0+\delta]$. In particular $I\subset \Theta_+$. Suppose that $\int_0^{2\pi}b(\gamma)\cdot\gamma'\dtheta=0$ for every $b\in C^\infty_c(Y;Y)$. Let $\psi_k\in C^\infty_c(Y)$ with $0\le\psi_k\le1$, $\psi_k=1$ on the compact set $\gamma(I)$ and $\psi_k=0$ outside its $\frac1k$-neighbourhood (mollify the indicator of the $\frac1{2k}$-neighbourhood). By periodicity,
inserting $\psi_kv$ in place of $b$ we obtain $\int_{\theta_0-\pi}^{\theta_0+\pi}\psi_k(\gamma)\,v\cdot\gamma'\dtheta=0$, and by dominated convergence
\begin{equation*}
 \int_{\theta_0-\pi}^{\theta_0+\pi}\mathbf 1_{\gamma(I)}(\gamma(\theta))\,v\cdot\gamma'(\theta)\dtheta=0 .
\end{equation*}
But the integrand is $\ge0$ outside $E$: it vanishes if $\gamma(\theta)\notin\gamma(I)$ or $\gamma'(\theta)=0$. Otherwise $\gamma(\theta)=\gamma(\theta_1)$ for some $\theta_1\in I\subset \Theta_+$, so $\gamma'(\theta)=\gamma'(\theta_1)$ by Step 1 and $v\cdot\gamma'(\theta)\ge\frac12|v|^2$. On $I$ it is $\ge\frac12|v|^2$. Since $E$ is null, the integral is $\ge\delta|v|^2>0$, a contradiction.

\proofstep{Step 3: radial curl in \ref{lemma:nonneutral:b}.} Let $b\in C^\infty_c(\R^3;\R^3)$ with $\int_0^{2\pi}b(\nu_c)\cdot\nu_c'\dtheta\ne0$, fix $\phi\in C^\infty_c((\frac14,4))$ with $\phi=1$ on $[\frac12,3]$, and set
\begin{equation*}
 \tilde b(e):=\frac{\phi(|e|)}{|e|}\Big(b(\hat e)-\big(\hat e\cdot b(\hat e)\big)\,\hat e\Big),\qquad\hat e:=\frac e{|e|}.
\end{equation*}
Then $\tilde b\in C^\infty_c(\R^3;\R^3)$. On $S^2$, $\tilde b(e)=b(e)-(e\cdot b(e))\,e$ differs from $b$ by a multiple of $e$, and $\nu_c'\perp\nu_c$, so the line integral is unchanged. 
On the shell $\{\frac12\le|e|\le3\}$, $\tilde b(e)=|e|^{-1} \tilde b(e/|e|)$, so that
$t \tilde b(te)=\tilde b(e)$  for $t$ close to 1.
Differentiating we get $\tilde b+(D\tilde b)e=0$.  Similarly, 
differentiating $\tilde b(e)\cdot e=0$ we get $\tilde b + (D\tilde b)^Te=0$. 
Therefore $(\curl\tilde b)\times e=(D\tilde b-(D\tilde b)^T)e=0$, so that $\curl\tilde b$ is radial.
Hence $b_0:=\tilde b$ has the required properties.
\end{proof} 
The cutoff near $0$ cannot be avoided: on the shell, $\mathrm{curl}\,\tilde b$ is radial and divergence free, hence of the form $\zeta_0(e/|e|)\,e/|e|^3$ with $\zeta_0:=(\mathrm{curl}\,\tilde b)\cdot e$ on $S^2$, which extends smoothly to $0$ only if $\zeta_0\equiv0$, and then the line integral vanishes.

\section{{The F\"oppl--von K\'arm\'an problem: proof of Theorem \ref{thm:fvkinterp}}}\label{sec:fvk}
The F\"oppl--von K\'arm\'an case shows the strategy in its simplest form: the integrand of the lobe functional is a smooth function of $\nabla u$ times $\det D^2u$, and the test functions enter only through their size.
The strategy was explained in Section~\ref{subsectionsketch}.
Section~\ref{sec:nl} follows the same steps for plates.

\begin{proof}[Proof of Theorem \ref{thm:fvkinterp}]
The constants $C$, $c$ depend only on $\varphi$, the mollifier $\omega$ and the fixed choices of $b$ and $\chi_8$ below.

By Lemma \ref{lemma:nonneutral}\ref{lemma:nonneutral:a}, replacing $b$ by $-b$ if needed, we fix $b\in C^\infty_c(\R^2;\R^2)$ such that the number $\lambda_c$ of Sections~\ref{subsectionsketch} and~\ref{sec:nonneutral}, the definition of which we repeat here, is positive:
\begin{equation*}
 \lambda_c=\int_0^{2\pi}b(\gamma_c)\cdot\gamma_c'\dtheta>0,\qquad\zeta:=\mathrm{curl}\,b\in C^\infty_c(\R^2).
\end{equation*}
{Since $\nabla u_c(2e^{i\theta})=\gamma_c(\theta)$, $\Lambda(u_c)=\lambda_c$.} Let $(w,u)\in\mathcal A_{\rm FvK}$ and
\begin{equation*}
 M:=\|e(w,u)\|_{L^2(B_1)} .
\end{equation*}

\proofstep{Step 1: extension.} Fix $\chi_8\in C^\infty_c(B_8)$ with $\chi_8=1$ on $B_4$. Let $U:=u$ on $B_1$ and $U:=\chi_8u_c$ on $\R^2\setminus B_1$, and $W:=w$ on $B_1$, $W:=\chi_8w_c$ on $\R^2\setminus B_1$. Since the traces agree, $U\in W^{2,2}(\R^2)$ and $W\in W^{1,2}(\R^2;\R^2)$. Outside $B_1$, $|\nabla U|\le C$ and $|D^2U|\le C|x|^{-1}$, since $\nabla u_c$ is $0$-homogeneous. The cutoff $\chi_8$ makes $U$ an admissible function for the global estimate of Theorem \ref{thm:createdcharge}.  Moreover:
\begin{itemize}
\item[(F1)] $\|D^2U\|^2_{L^2(\R^2)}\le\int_{B_1}|D^2u|^2\dx+C$;
\item[(F2)] $\det D^2U=-\mathrm{curl}\,\mathrm{curl}\,e(W,U)$ in $\mathcal D'(B_4)$, with $e(W,U)=e(w,u)\mathbf 1_{B_1}$ on $B_4$;
\item[(F3)] $U=u_c$ on $B_4\setminus B_1$, so $U$ is of class $C^2$ on $\{1<|x|<4\}$.
\end{itemize}
(F2) holds because $\mathrm{curl}\,\mathrm{curl}\,\mathrm{sym}\nabla W=0$ and $\mathrm{curl}\,\mathrm{curl}(\frac12\nabla U\otimes\nabla U)=-\det D^2U$ for $U\in W^{2,2}_{\rm loc}$, and because $e(w_c,u_c)=0$ on $\R^2\setminus\{0\}$. As usual, $U_m:=P_mU$. In the rest of the proof $m\ge1$, so that $\supp\Omega_m\subset B_{1/4}$ and, by (K1), $U_m$ on a set $Y$ depends only on $U$ on $Y+B_{1/4}$.

\proofstep{Step 2: the lobe functional is fixed by the boundary data.} By (F3) and (K1), for $m\ge1$ the function $U_m$ coincides with $\Omega_m*u_c$ on $Y:=\{\frac74<|x|<\frac94\}$.
Since $u_c\in C^2(\R^2\setminus\{0\})$, $U_m\to u_c$ in $C^2(Y)$ as $m\to\infty$, and Lemma~\ref{lemma:Lambda}\ref{lemma:Lambda:cont} gives {$\Lambda(\Omega_m*u_c)\to\Lambda(u_c)=\lambda_c$}. We fix $m_0\ge1$ with
\begin{equation}\label{eq:fvktop}
 {\Lambda(U_m)=\Lambda(\Omega_m*u_c)}\ge\tfrac34\lambda_c\qquad\text{for all }m\ge m_0 .
\end{equation}
The number $m_0$ depends only on $\varphi$ and the fixed choices, and not on the competitor.

\proofstep{Step 3: Stokes' theorem.} Since $\Omega_m\in C^\infty_c(\R^2)$, $U_m\in C^\infty(\R^2)$ for every $m$, and Lemma~\ref{lemma:Lambda}\ref{lemma:Lambda:a} applies to $U_m${: $\Lambda(U_m)=\int_{B_2}\zeta(\nabla U_m)\det D^2U_m\dx$}. Since $D^2U_m=P_mD^2U$, the definition of the created charge reads $\det D^2U_m=P_m\det D^2U+\mathcal Q_m(U)$, and we obtain
\begin{equation}\label{eq:fvksplit}
 {\Lambda(U_m)}=\int\psi_m\,P_m\det D^2U\dx+\int\psi_m\,\mathcal Q_m(U)\dx,\qquad {\psi_m:=\mathbf 1_{B_2}\,\zeta(\nabla U_m).}
\end{equation}
The indicator function keeps the test functions away from the (unphysical) cutoff region $B_8\setminus B_4$.
The test functions satisfy
\begin{equation}\label{eq:psiC2}
 |\psi_m|\le\|\zeta\|_\infty\,{\mathbf 1_{B_2}},
\end{equation}
and this is all that is used about them. {They are not continuous, but they enter the membrane part only after mollification.}

\proofstep{Step 4: membrane part.} Let $m\ge1$. {Since $\det D^2U\in L^1(\R^2)$ and the kernel $\Omega_m$ is even, Fubini's theorem and (F2) give}
\begin{equation*}
 \int\psi_m P_m\det D^2U\dx=\int(P_m\psi_m)\det D^2U\dx=-\int e(W,U):\cof D^2P_m\psi_m\dx .
\end{equation*}
The identity of (F2) may be tested with {$P_m\psi_m=\Omega_m*\psi_m\in C^\infty_c(B_{9/4})$, since $\psi_m$ is bounded, $\supp\psi_m\subset\overline B_2$} and $\supp\Omega_m\subset B_{1/4}$. Both derivatives fall on the kernel: $D^2P_m\psi_m=D^2\Omega_m*\psi_m$, and $D^2\Omega_m=\nabla\omega_m*\nabla\Omega_{m+1}$, so that by (K2)
\begin{equation}\label{eq:D2Omega}
 \|D^2\Omega_m\|_1\le\|\nabla\omega_m\|_1\|\nabla\Omega_{m+1}\|_1\le\|\nabla\omega\|_1^2\,\varepsilon_m^{-1}\varepsilon_{m+1}^{-1}=2\|\nabla\omega\|_1^2\,\varepsilon_m^{-2}.
\end{equation}
By Young's inequality, \eqref{eq:psiC2} and {$|B_2|\le16$},
\begin{equation*}
 \|D^2P_m\psi_m\|_2\le\|D^2\Omega_m\|_1\|\psi_m\|_2\le {8}\|\nabla\omega\|_1^2\|\zeta\|_\infty\varepsilon_m^{-2} .
\end{equation*}
Since $e(W,U)=e(w,u)\mathbf 1_{B_1}$ on $B_4$ and $\varepsilon_m^{-2}=4^m$,
\begin{equation}\label{eq:fvkmem}
 \Big|\int\psi_m P_m\det D^2U\dx\Big|\le\|e(w,u)\|_{L^2(B_1)}\|D^2P_m\psi_m\|_2\le \Cmem\,M\,4^m ,
\end{equation}
with $\Cmem:=8\|\nabla\omega\|_1^2\|\zeta\|_\infty$.

\proofstep{Step 5: every scale creates charge.} Let $m\ge m_0$ with $\Cmem M4^m\le\frac14\lambda_c$. By \eqref{eq:fvktop}, \eqref{eq:fvksplit}, \eqref{eq:fvkmem} and \eqref{eq:psiC2},
\begin{equation}\label{eq:fvkcharge}
 \tfrac12\lambda_c\le\Lambda(U_m)-\int\psi_m\,P_m\det D^2U\dx=\int\psi_m\,\mathcal Q_m(U)\dx\le\|\zeta\|_\infty\|\mathcal Q_m(U)\|_{L^1(\R^2)} .
\end{equation}
If $M=0$, this holds for all $m\ge m_0$, which contradicts Theorem~\ref{thm:createdcharge}. Hence $M>0$.

\proofstep{Step 6: counting scales.} Let $m_*$ be the largest integer with $\Cmem4^{m_*}M\le\frac14\lambda_c$, and let $N$ be the number of integers in $[m_0,m_*]$. Then $m_*\ge\frac12\log_2\frac{\lambda_c}{4\Cmem M}-1$, so that
\begin{equation*}
 N\ge m_*-m_0+1\ge\tfrac12\log_2\frac1M-C .
\end{equation*}
By \eqref{eq:fvkcharge} for these $N$ scales, Theorem~\ref{thm:createdcharge} applied to $U$, and (F1),
\begin{equation*}
 \frac{\lambda_c}{2\|\zeta\|_\infty}\,N\le\sum_{m=m_0}^{m_*}\|\mathcal Q_m(U)\|_{L^1(\R^2)}\le C\|D^2U\|^2_{L^2(\R^2)}\le C\int_{B_1}|D^2u|^2\dx+C .
\end{equation*}
Together with the lower bound for $N$ this is the assertion.
\end{proof}

By Lemma~\ref{lemmaequivalence}, this also proves Theorem~\ref{thm:fvk}.

\section{Nonlinear plates: proof of Theorem \ref{thm:interp}}\label{sec:nl}

\subsection{The vector field and Gauss' formula}
Write $\R^6\ni(p,q)$ for the two columns of a $3\times2$ matrix and $n(p,q):=p\times q$, so that $n(Du)=\partial_1u\times\partial_2u$ is a normal vector of the surface $u$. By Lemma \ref{lemma:nonneutral}\ref{lemma:nonneutral:b} we fix $b_0\in C^\infty_c(\R^3;\R^3)$ with $\int_0^{2\pi}b_0(\nu_c)\cdot \nu_c'\dtheta>0$ (replace $b_0$ by $-b_0$ if needed) and $(\mathrm{curl}\,b_0)(e)\parallel e$ for $\frac12\le|e|\le3$, and set
\begin{equation*}
 b(p,q):=Dn(p,q)^T\,b_0\big(n(p,q)\big)\in C^\infty(\R^6;\R^6),\qquad Z(p,q):=(\mathrm{curl}\,b_0)(p\times q)\cdot(p\times q)\in C^\infty(\R^6),
\end{equation*}
and $K:=\{(p,q):|p|^2+|q|^2\le5\}$, on which $b$, $Db$ and $Z$ are bounded. By the chain rule, for any $C^1$ map $\Phi$ with values in $\R^6$,
\begin{equation}\label{eq:bpull}
 b(\Phi)\cdot\partial_i\Phi=b_0(n\circ\Phi)\cdot\partial_i(n\circ\Phi) ,
\end{equation}
so {$\Lambda(u)$ is the line integral of $b_0$ along the loop $\theta\mapsto n(Du(2e^{i\theta}))$ of normals. Away from the origin} the map $Du_c$ takes values in $O(2,3)\subset K$, and $n(Du_c(re^{i\theta}))=\Gamma(\theta)\times\Gamma'(\theta)=\nu_c(\theta)$ {for every $r>0$}. Hence, for this field $b$, the number $\lambda_c$ defined in Section~\ref{sec:nonneutral} is
\begin{equation*}
 {\lambda_c=\Lambda(u_c)=\int_0^{2\pi}b_0(\nu_c)\cdot \nu_c'\dtheta>0 .}
\end{equation*}

\begin{lemma}[Gauss' formula]\label{lemma:gauss}
Let $u$ be of class $C^3$ on an open set where $\Phi:=Du$ takes values in $K$, and let $g:=Du^TDu$, $n:=\partial_1u\times\partial_2u$, $\Det(u):=\partial_{11}u\cdot\partial_{22}u-|\partial_{12}u|^2=\sum_{\ell=1}^3\det D^2u^\ell$. Then
\begin{equation*}
 S(\Phi)[\partial_1\Phi,\partial_2\Phi]=Z(\Phi)\,\Det(u)+\mathcal R(u),\qquad|\mathcal R(u)|\le C|Dg|^2\mathbf 1_{\{|n|\ge\frac12\}}+C|D^2u|^2\mathbf 1_{\{|n|<\frac12\}} .
\end{equation*}
\end{lemma}
\begin{proof}
By Lemma \ref{lemma:Lambda}\ref{lemma:Lambda:a} and \eqref{eq:bpull}, $S(\Phi)[\partial_1\Phi,\partial_2\Phi]=\mathrm{curl}(b_0(n)\cdot Dn)$, and
the elementary identity $Y\cdot DfX-X\cdot DfY=(\mathrm{curl}\,f)\cdot(X\times Y)$ for $f\in C^1(\R^3;\R^3)$ shows
\begin{equation*}
 \mathrm{curl}\big(b_0(n)\cdot Dn\big)=\partial_2n\cdot Db_0(n)\partial_1n-\partial_1n\cdot Db_0(n)\partial_2n=(\mathrm{curl}\,b_0)(n)\cdot(\partial_1n\times\partial_2n).
\end{equation*}

Where $|n|<\frac12$: since $\Phi\in K$, $|\partial_in|\le2|Du|\,|D^2u|\le C|D^2u|$, $|Z(\Phi)|\le C$ and $|\Det(u)|\le|D^2u|^2$, so both $S(\Phi)[\partial_1\Phi,\partial_2\Phi]$ and $Z(\Phi)\,\Det(u)$ are bounded by $C|D^2u|^2$, and so is their difference $\mathcal R(u)$.

Where $|n|\ge\frac12$: since $|n|\le|p|\,|q|\le\frac12(|p|^2+|q|^2)\le\frac52$, the curl of $b_0$ is parallel to $n$, i.e.\ $(\mathrm{curl}\,b_0)(n)=Z(\Phi)\,n/|n|^2$, and
\begin{equation*}
 S(\Phi)[\partial_1\Phi,\partial_2\Phi]=\frac{Z(\Phi)}{|n|^2}\,n\cdot(\partial_1n\times\partial_2n).
\end{equation*}
Two classical formulas of surface theory, in a form without denominators, finish the proof. Both follow from Lagrange's identity
\begin{equation}\label{eq:lagrange}
 (a\times b)\cdot(c\times d)=(a\cdot c)(b\cdot d)-(a\cdot d)(b\cdot c)\qquad\text{for }a,b,c,d\in\R^3 ,
\end{equation}
which for $a=c=\partial_1u$ and $b=d=\partial_2u$ reads $|n|^2=\det g$.

(i) Let $\widetilde{\II}_{ij}:=n\cdot\partial_{ij}u$. Differentiating $n\cdot\partial_ju=0$ shows $\partial_in\cdot\partial_ju=-\widetilde{\II}_{ij}$, and \eqref{eq:lagrange} with $a,b=\partial_1u,\partial_2u$ and $c,d=\partial_1n,\partial_2n$ yields
\begin{equation*}
 n\cdot(\partial_1n\times\partial_2n)=\widetilde{\II}_{11}\widetilde{\II}_{22}-\widetilde{\II}_{12}\widetilde{\II}_{21}=\det\widetilde{\II} .
\end{equation*}
With $\nu=n/|n|$ and the second fundamental form $\II=\widetilde{\II}/|n|$, this is $\nu\cdot(\partial_1\nu\times\partial_2\nu)=\det\II/|n|=K_G\sqrt{\det g}$, with $K_G$ the Gaussian curvature: the Jacobian of the Gauss map (the Weingarten equations, see e.g.\ \cite[Section 3-3]{DoCarmo}).

(ii) Since $|n|\ge\frac12$, the vectors $\partial_1u$, $\partial_2u$, $n$ form a basis of $\R^3$, and $n$ is orthogonal to the other two. Hence every $v\in\R^3$ is $v=(g^{-1})_{kl}(v\cdot\partial_ku)\,\partial_lu+|n|^{-2}(v\cdot n)\,n$. We take the scalar product with $w\in\R^3$ and multiply by $|n|^2=\det g$. Since $\det g\,g^{-1}=\cof g$, we obtain
\begin{equation*}
 |n|^2\,v\cdot w=(v\cdot n)(w\cdot n)+(\cof g)_{kl}(v\cdot\partial_ku)(w\cdot\partial_lu) .
\end{equation*}
With $\Gamma_{ij,k}:=\partial_{ij}u\cdot\partial_ku=\frac12(\partial_ig_{jk}+\partial_jg_{ik}-\partial_kg_{ij})$ (the Christoffel symbols of the first kind, \cite[Section 4-3]{DoCarmo}), applied first to $(v,w)=(\partial_{11}u,\partial_{22}u)$ and then to $(\partial_{12}u,\partial_{12}u)$, this gives
\begin{equation}\label{eq:DetII}
 |n|^2\,\Det(u)=\det\widetilde{\II}+(\cof g)_{kl}\big(\Gamma_{11,k}\Gamma_{22,l}-\Gamma_{12,k}\Gamma_{12,l}\big).
\end{equation}
Combining (i) and (ii), where $|n|\ge\frac12$,
\begin{equation*}
 S(\Phi)[\partial_1\Phi,\partial_2\Phi]=Z(\Phi)\,\Det(u)-\frac{Z(\Phi)}{|n|^2}(\cof g)_{kl}\big(\Gamma_{11,k}\Gamma_{22,l}-\Gamma_{12,k}\Gamma_{12,l}\big),
\end{equation*}
and the last term is bounded by $C|Dg|^2$, since $|Z(\Phi)|\le C$, $|n|\ge\frac12$, $|\cof g|=|g|\le5$ and $|\Gamma_{ij,k}|\le\frac32|Dg|$.
\end{proof}
The point is that no term of the form $|D^2u|\,|Dg|$ appears. The curl of $b_0$ is normal to the spheres on the shell, so only the normal component $\det\widetilde{\II}$ of $\partial_1n\times\partial_2n$ is seen. For a general $b_0$, the tangential component of $\partial_1n\times\partial_2n$, which involves $\nabla\det g=\nabla|n|^2$, would produce such a term. In \eqref{eq:DetII} the tangential components $\Gamma_{ij,k}$ of $D^2u$ are first derivatives of $g$, and they enter only quadratically.

\subsection{The proof}\label{sec:nlproof}

\begin{proof}[{Proof of Theorem \ref{thm:interp}}]
Constants depend on $\Gamma$, the mollifier $\omega$ and the fixed choices of $b_0$ and $\chi_8$. Let $u\in\mathcal A_{\rm NL}$, $\delta:=\dist(Du,O(2,3))$ and
\begin{equation*}
 M:=\|\delta\|_{L^2(B_1)} .
\end{equation*}
We may assume $M\le1$, since otherwise the right-hand side of the assertion is negative.
The parameter $\tau\in(0,1]$
 is chosen in Step~7. It depends only on $\lambda_c$ and on generic constants. The steps are those of Section~\ref{sec:fvk}. The slope bound (Step~3) and the error term in Gauss' formula (Step~6) are new.

\proofstep{Step 1: extension.} With $\chi_8\in C^\infty_c(B_8)$, $\chi_8=1$ on $B_4$, let $U:=u$ on $B_1$ and $U:=\chi_8u_c$ on $\R^2\setminus B_1$, $g:=DU^TDU$, and extend $\delta$ by $0$ outside $B_1$. Then $U\in W^{2,2}(\R^2;\R^3)$ has compact support, $DU\in O(2,3)$ on $B_4\setminus B_1$, and $|DU|\le C$, $|D^2U|\le C|x|^{-1}$ on $\R^2\setminus B_1$. Moreover:
\begin{itemize}
\item[(U1)] $\|D^2U\|^2_{L^2(\R^2)}\le\int_{B_1}|D^2u|^2\dx+C$;
\item[(U2)] $|DU|^2\le4+2\delta^2$ on $B_4$ (since $|R|^2=2$ for $R\in O(2,3)$), and $|DU|^2\le C+2\delta^2$ on $\R^2$;
\item[(U3)] $\Det(U)=-\frac12\mathrm{curl}\,\mathrm{curl}(g-\mathrm{Id})$ in $\mathcal D'(B_4)$, and $g-\mathrm{Id}=G_1+G_2$ on $B_4$ with $G_1,G_2$ supported in $\overline B_1$, $\|G_1\|_2\le CM$ and $\|G_2\|_1\le CM^2$;
\item[(U4)] $U=u_c$ on $B_4\setminus B_1$.
\end{itemize}
The identity in (U3) is a direct computation for smooth maps, $\partial_{11}u\cdot\partial_{22}u-|\partial_{12}u|^2=-\frac12\partial_{22}g_{11}+\partial_{12}g_{12}-\frac12\partial_{11}g_{22}$, and passes to $W^{2,2}$. It is the classical step in Gauss' proof of the Theorema Egregium: combined with \eqref{eq:DetII}, which follows from Lagrange's identity \eqref{eq:lagrange}, it expresses $\det\II=K_G\det g$ through $g$ and its derivatives alone, which is Brioschi's formula for the Gaussian curvature $K_G$; see \cite[Section 4-3]{DoCarmo} for the Theorema Egregium.

For the splitting, let $G_1:=(g-\mathrm{Id})\mathbf 1_{B_1\cap\{\delta<1\}}$ and $G_2:=(g-\mathrm{Id})\mathbf 1_{B_1\cap\{\delta\ge1\}}$. Since $g=\mathrm{Id}$ on
$B_4\setminus\overline B_1$, $g-\mathrm{Id}=G_1+G_2$ on $B_4$.
On the set where $\delta<1$,
necessarily $|DU|\le \sqrt 2+\delta\le 1+\sqrt2$.  The map
$F\mapsto F^TF-\mathrm{Id}$ is Lipschitz on $B_{\sqrt2+1}\subset\R^{3\times 2}$, and it vanishes on $O(2,3)$, so $|G_1|\le C\delta$. On the set where $\delta\ge1$, $|DU|\le\sqrt2+\delta$ gives
$|G_2|\le\sqrt2+|DU|^2\le C\delta^2$. The bounds in (U3) follow.

As in Section~\ref{sec:fvk}, $U_m:=P_mU$. For $m\ge1$, the functions $U_m$, $\VarB_m(DU)$ and $\mathcal Q_m(U^\ell)$ on a set $Y$ depend only on $U$ on $Y+B_{1/4}$.

\proofstep{Step 2: the lobe functional is fixed by the boundary data.} As in Step~2 of Section~\ref{sec:fvk}, by (U4) the function $U_m$ coincides with $\Omega_m*u_c$ on {$\{\frac74<|x|<\frac94\}$, and it converges to $u_c$ in $C^2$ on this neighbourhood of $\partial B_2$, since $u_c\in C^2(\R^2\setminus\{0\};\R^3)$. By Lemma~\ref{lemma:Lambda}\ref{lemma:Lambda:cont}, $\Lambda(\Omega_m*u_c)\to\Lambda(u_c)=\lambda_c$.} We fix $m_0\ge1$, depending only on $\Gamma$ and the fixed choices, with
\begin{equation}\label{eq:nltop}
{\Lambda(U_m)=\Lambda(\Omega_m*u_c)}\ge\tfrac34\lambda_c\qquad\text{for all }m\ge m_0 .
\end{equation}

\proofstep{Step 3: admissible scales and slope bound.} We call a scale $m$ admissible if
\begin{equation}\label{eq:nladm}
 m\ge m_0\qquad\text{and}\qquad4^mM\le\tau .
\end{equation}
Since $M\le1$ and $\tau\le1$, this implies $4^mM^2\le\tau M\le \tau\le 1$. For admissible $m$, by Lemma~\ref{lemma:loc}\ref{lemma:loc:a}, (U2) and (K2), on {$\overline B_2$ (where $P_m|DU|^2$ involves $DU$ only on $B_{9/4}\subset B_4$)},
\begin{equation*}
 |DU_m|^2\le P_m|DU|^2\le4+2\|\Omega_m\|_\infty\|\delta\|^2_2\le4+2\|\omega\|_\infty4^mM^2\le4+2\|\omega\|_\infty\tau\le5,
\end{equation*}
if $\tau\le1/(2\|\omega\|_\infty)$. So $DU_m$ takes values in $K$ on {$\overline B_2$}, and Lemma \ref{lemma:gauss} applies to $U_m$ on {$B_2$}. Moreover, by the second bound in (U2), for every $k\in\mathbb Z$ with $4^kM\le\tau$ and every $x\in\R^2$
\begin{equation}\label{eq:nlslope}
 \fint_{B_{\varepsilon_k/2}(x)}|DU|^2\dy\le C+\frac8\pi\varepsilon_k^{-2}\|\delta\|_2^2\le C+\frac8\pi\,4^kM^2\le C .
\end{equation}

\proofstep{Step 4: Stokes' theorem and Gauss' formula.} Let $m$ be admissible. By Lemma \ref{lemma:Lambda}\ref{lemma:Lambda:a} {and Lemma \ref{lemma:gauss} on $B_2$,}
\begin{equation*}
{\Lambda(U_m)=\int_{B_2}\big[Z(DU_m)\Det(U_m)+\mathcal R(U_m)\big]\dx .}
\end{equation*}
With $\Det(U_m)=P_m\Det(U)+\sum_\ell \mathcal Q_m(U^\ell)$, which is the definition of the created charge of the components $U^\ell$ of $U$, and with $\hat\psi_m:=\mathbf 1_{B_2}\,Z(DU_m)$, we obtain
\begin{equation}\label{eq:nlsplit}
{\Lambda(U_m)}=\int\hat\psi_mP_m\Det(U)\dx+\sum_{\ell=1}^3\int\hat\psi_m\,\mathcal Q_m(U^\ell)\dx
 +{\int_{B_2}\mathcal R(U_m)\dx .}
\end{equation}
By Step 3, $|\hat\psi_m|\le C\mathbf 1_{B_2}$.

\proofstep{Step 5: membrane part.} By (U3), tested with $P_m\hat\psi_m\in C^\infty_c(B_{9/4})$, $\int\hat\psi_m P_m\Det(U)\dx=-\frac12\int(g-\mathrm{Id}):\cof D^2P_m\hat\psi_m\dx$. Since $D^2P_m\hat\psi_m=D^2\Omega_m*\hat\psi_m$, \eqref{eq:D2Omega} and Young's inequality yield $\|D^2P_m\hat\psi_m\|_2+\|D^2P_m\hat\psi_m\|_\infty\le C\varepsilon_m^{-2}=C4^m$. Hence, for admissible $m$,
\begin{equation}\label{eq:nlmem}
 \Big|\int\hat\psi_m P_m\Det(U)\dx\Big|\le\|G_1\|_2\|D^2P_m\hat\psi_m\|_2+\|G_2\|_1\|D^2P_m\hat\psi_m\|_\infty
 \le C\big(M+M^2\big)4^m\le C\tau .
\end{equation}

\proofstep{Step 6: error term in Gauss' formula.} Let $m$ be admissible. By \eqref{eq:nlslope}, Lemma \ref{lemma:secondmoments} applies to $U$ with $\tildeM^2=C$ and with every $m_*\in\mathbb Z$ such that $4^{m_*}M\le\tau$; in particular (with $m_*=m$) $\VarB_m(DU)\le C$, hence $|D^2U_m|^2\le C\varepsilon_m^{-2}$ by Lemma \ref{lemma:amp}\ref{lemma:amp:a}. The metric of the mollified map is $g_m:=DU_m^TDU_m=P_mg-\mathrm{Cov}_m$, with $\mathrm{Cov}_m:=\mathrm{Cov}_m(U)$, so by Lemma \ref{lemma:amp}\ref{lemma:amp:b}, \ref{lemma:amp:c}
\begin{equation*}
 |Dg_m|\le|DP_m(g-\mathrm{Id})|+C\varepsilon_m^{-1}\VarB_m(DU),\qquad|g_m-\mathrm{Id}|\le|P_m(g-\mathrm{Id})|+C\,\VarB_m(DU) .
\end{equation*}
Where $|n(DU_m)|<\frac12$, $\det g_m=|n(DU_m)|^2<\frac14$, so $g_m$ has an eigenvalue below $\frac12$ and $|g_m-\mathrm{Id}|\ge\frac12$. With $|D^2U_m|^2\le C\varepsilon_m^{-2}$, Lemma \ref{lemma:gauss} implies $|\mathcal R(U_m)|\le C|Dg_m|^2+C\varepsilon_m^{-2}|g_m-\mathrm{Id}|^2$ on $B_2$, so
\begin{equation*}
{\int_{B_2}|\mathcal R(U_m)|\dx\le C\int_{B_2}}\Big(|DP_m(g-\mathrm{Id})|^2+\varepsilon_m^{-2}|P_m(g-\mathrm{Id})|^2+\varepsilon_m^{-2}\VarB_m(DU)^2\Big)\dx.
\end{equation*}
For the metric terms note that on {$B_2$}, by (K1) and (U3), $P_m(g-\mathrm{Id})=P_m(G_1+G_2)$. By (K2) and Young's inequality for convolutions, $\int\big(|DP_mG_1|^2+\varepsilon_m^{-2}|P_mG_1|^2\big)\dx\le C\varepsilon_m^{-2}\|G_1\|^2_2\le C4^mM^2$ and $\int\big(|DP_mG_2|^2+\varepsilon_m^{-2}|P_mG_2|^2\big)\dx\le C\varepsilon_m^{-4}\|G_2\|^2_1\le C(4^mM^2)^2$. Since $4^mM^2\le\tau M\le\tau$,
\begin{equation}\label{eq:nlgauss}
 {\int_{B_2}|\mathcal R(U_m)|\dx}\le C\varepsilon_m^{-2}\int_{\R^2}\VarB_m(DU)^2\dx+C\tau .
\end{equation}

\proofstep{Step 7: every scale creates charge or variance.} Let $m$ be admissible. By \eqref{eq:nltop}, \eqref{eq:nlsplit}, \eqref{eq:nlmem}, \eqref{eq:nlgauss} and $|\hat\psi_m|\le C$,
\begin{equation*}
 \tfrac34\lambda_c\le {\Lambda(U_m)}\le \Cerr\tau+C\sum_{\ell=1}^3\|\mathcal Q_m(U^\ell)\|_{L^1(\R^2)}+C\varepsilon_m^{-2}\int_{\R^2}\VarB_m(DU)^2\dx ,
\end{equation*}
where $\Cerr$ does not depend on $\tau$.
We fix $\tau:=\min\{1,1/(2\|\omega\|_\infty),\lambda_c/(4\Cerr)\}$. Then, for every admissible $m$,
\begin{equation}\label{eq:nlcharge}
 \tfrac12\lambda_c\le C\sum_{\ell=1}^3\|\mathcal Q_m(U^\ell)\|_{L^1(\R^2)}+C\varepsilon_m^{-2}\int_{\R^2}\VarB_m(DU)^2\dx .
\end{equation}
If $M=0$, every $m\ge m_0$ is admissible, and summing \eqref{eq:nlcharge} over $m\ge m_0$ contradicts Theorem~\ref{thm:createdcharge} and Lemma~\ref{lemma:secondmoments}, which bound the sum of the right-hand side by $C\|D^2U\|_2^2$ (the constant in Lemma~\ref{lemma:secondmoments} does not depend on $m_*$, which is arbitrary if $M=0$). Hence $M>0$.

\proofstep{Step 8: counting scales.} Let $m_*$ be the largest integer with $4^{m_*}M\le\tau$, so that $m_*\ge\frac12\log_2\frac\tau M-1$. The admissible scales are the integers in $[m_0,m_*]$. Their number $N$ satisfies $N\ge m_*-m_0+1\ge\frac12\log_2\frac1M-C$. We sum \eqref{eq:nlcharge} over them. By Theorem \ref{thm:createdcharge}, applied to each component $U^\ell\in W^{2,2}(\R^2)$, with $\sum_\ell\|D^2U^\ell\|_2^2=\|D^2U\|_2^2$, by Lemma \ref{lemma:secondmoments}, and by (U1),
\begin{equation*}
 \begin{split}
 \tfrac12\lambda_c\,N&\le C\sum_{\ell=1}^3\sum_{m\in\mathbb Z}\|\mathcal Q_m(U^\ell)\|_{L^1(\R^2)}+C\sum_{m\le m_*}\varepsilon_m^{-2}\int_{\R^2}\VarB_m(DU)^2\dx\\
 &\le C\|D^2U\|_2^2\le C\int_{B_1}|D^2u|^2\dx+C .
 \end{split}
\end{equation*}
Together with the lower bound for $N$ this is the assertion.
\end{proof}

By Lemma~\ref{lemmaequivalence}, this also proves Theorem~\ref{thm:nl}.

\subsection{A disk with a hole}\label{app:annulus}

The argument uses the competitor only through global quantities, and the boundary data only on a circle outside $B_1$. Hence it also applies to a disk with a hole anywhere in it, $B_1\setminus\overline B_R(x_0)$: the competitor is extended into the hole, and the extension is not seen by a mollification on a scale much larger than $R$. The bending is then at least of order $\log\frac1R$, and the same lower bound for the energy holds with $\log\frac1R$ in place of $\log\frac1h$ if $R\ge h$, as long as the hole is at distance at least $R$ from $\partial B_1$. The constant does not depend on $x_0$: the position of the hole, and with it the position of the core of a competitor, does not matter. If the hole contains $B_{R/2}$, the cone itself is admissible and has no core, so the bound is sharp. While one could repeat the proof, it is sufficient to apply the previous result to the extension.

\begin{corollary}[Disk with a hole]\label{cor:annulus}
Let $\Gamma$ be as in Theorem \ref{thm:nl}. There are $c>0$ and $C$, depending only on $\Gamma$, such that the following holds for $x_0\in\R^2$ and $R>0$ with $B_{2R}(x_0)\subset B_1$, and every $u\in W^{2,2}(B_1\setminus\overline B_R(x_0);\R^3)$ with $u=u_c$, $Du=Du_c$ on $\partial B_1$.
\begin{enumerate}
\item\label{cor:annulus:a} With $M:=\|\dist(Du,O(2,3))\|_{L^2(B_1\setminus B_R(x_0))}$,
\begin{equation*}
 \int_{B_1\setminus B_R(x_0)}|D^2u|^2\dx\ge c\log\frac1{\max\{R,M\}}-C .
\end{equation*}
\item\label{cor:annulus:b} For $h\in(0,1]$ with $h\le R$,
\begin{equation*}
 \int_{B_1\setminus B_R(x_0)}\dist^2(Du,O(2,3))+h^2|D^2u|^2\dx\ge c\,h^2\log\frac1R .
\end{equation*}
\end{enumerate}
Conversely, if $|x_0|\le\frac R2$, then $u_c$ is admissible, with $M=0$, and $\int_{B_1\setminus B_R(x_0)}|D^2u_c|^2\dx\le\|\kappa_g\|^2_{L^2((0,2\pi))}\log\frac2R$; for $x_0=0$ it is $\|\kappa_g\|^2_{L^2((0,2\pi))}\log\frac1R$.
\end{corollary}
 For $R<h$ (and $B_{2R}(x_0)\subset B_1$) the same proof gives
 $c\,h^2\log\frac1h$, as in Theorem \ref{thm:nl} (in the notation of the proof, one replaces $R$ by $\max\{R, h\}$, and for  $R < R_0 \le  h$ uses
     that either $M \ge R_0^{1/2}$ or $\mathcal B\ge1$).
 
\begin{proof}
Constants depend only on $\Gamma$ and the fixed choices of Section~\ref{sec:nl}, not on $x_0$ and $R$. We write $A_R:=B_1\setminus\overline B_R(x_0)$ and $\mathcal B:=\int_{A_R}|D^2u|^2\dx$.

\proofstep{Upper bound.} If $|x_0|\le\frac R2$, then $B_{R/2}\subset B_R(x_0)$, so $u_c$ is admissible, and $\int_{B_1\setminus B_r}|D^2u_c|^2\dx=\|\kappa_g\|_2^2\log\frac1r$ with $r=\frac R2$, resp.\ $r=R$ if $x_0=0$.

\newcommand{\annulusdomain}{D_R}
\proofstep{Proof of \ref{cor:annulus:a}.} We extend $u$ to $B_1$ and apply
Theorem~\ref{thm:interp}.  The domain $\annulusdomain:=B_{2R}(x_0)\setminus\overline B_R(x_0)$ lies in $A_R$. Let $a$ be the affine map with the same mean value and the same mean gradient as $u$ on $\annulusdomain$. We define
$\hat u\in W^{2,2}(B_1;\R^3)$ by
$\hat u=u$ on $B_1\setminus B_R(x_0)$, and
$\hat u:=a+T(u-a)$ inside, where $T$ is a fixed extension operator from $W^{2,2}(B_2\setminus\overline B_1)$ to $W^{2,2}(B_2)$, rescaled to $\annulusdomain$. By scaling and Poincar\'e's inequality,
\begin{equation*}
 \int_{B_R(x_0)}|D^2\hat u|^2\dx+R^{-2}\int_{B_R(x_0)}|D\hat u-Da|^2\dx\le C\int_{\annulusdomain}|D^2u|^2\dx\le C\mathcal B .
\end{equation*}
With $\delta:=\dist(Du,O(2,3))$, we have $|Da|^2\le\fint_{\annulusdomain}|Du|^2\dx\le4+2\fint_{\annulusdomain}\delta^2\dx\le4+M^2/R^2$, and we obtain
\begin{equation}\label{eq:holeslope}
 \int_{B_R(x_0)}(1+|D\hat u|^2)\dx\le C H^2,\qquad H^2:=R^2(1+\mathcal B)+M^2 .
\end{equation}
Then $\hat u\in \mathcal A_{\rm NL}$,
with $\hat M:=\|\dist (D\hat u, O(2,3))\|_{L^2(B_1)}
\le M+CH$
and $\hat {\mathcal B}:=\|D^2\hat u\|^2_{L^2(B_1)}\le C\mathcal B$.
By Theorem~\ref{thm:interp} we obtain
\begin{equation*}
 C\mathcal B\ge c \log\frac1{M+CH}-C.
\end{equation*}
Since $H\le \sqrt2 \max\{(1+\mathcal B) R,M\}$,
and the term $\log\frac1{1+\mathcal B}$ can be absorbed in the left-hand side,
this implies the conclusion.

\proofstep{Proof of \ref{cor:annulus:b}.} Let $E$ denote the left-hand side, so that $E=M^2+h^2\mathcal B$, and let $c_0\in(0,1]$, $C_0\ge1$ be the constants of \ref{cor:annulus:a}, and $R_0:=e^{-4C_0/c_0}\le e^{-4}\le 1/8$.

Let first $R\ge R_0$. Then the annulus $B_1\setminus\overline B_{1-R_0}$ lies in the domain. Since $Du=Du_c$ on $\partial B_1$, and $Du_c$ is not constant there because $\Gamma$ is not a great circle, the trace and Poincar\'e inequalities on this annulus give $\mathcal B\ge c(R_0)$, hence $E\ge c(R_0)h^2\ge c\,h^2\log\frac1R$.

Let now $h\le R<R_0$. If $M^2\ge h^2\log\frac1R$, there is nothing to prove. Otherwise $M^2<h^2\log\frac1R\le R^2\log\frac1R\le R$, hence $\max\{R,M\}\le R^{1/2}$, and \ref{cor:annulus:a} yields $\mathcal B\ge\frac{c_0}2\log\frac1R-C_0\ge\frac{c_0}4\log\frac1R$, so that $E\ge\frac{c_0}4h^2\log\frac1R$.
\end{proof}

\section{Three-dimensional elasticity: proof of Theorem \ref{thm:3d}}\label{sec:3d}

The three-dimensional result is obtained as a consequence of the one for plates.
Since the scaling is not $h^2$, it is simpler to construct, from a given deformation in three dimensions,
a plate deformation with energy of the same order, than to use the $\Gamma$-convergence result of~\cite{FJM02}. The same was done for example in  \cite[Lemma 6.5]{ContiMaggi} for ridges.
The argument is a variant of the construction in the proof of \cite[Theorem 4.1]{FJM02}, with rotations chosen on cubes centred at every point instead of a grid, which avoids the interpolation of rotations.

\newcommand{\uR}{u_*}
\begin{proof}[Proof of Theorem~\ref{thm:3d}]
Constants depend on $\Gamma$ only. Let $\mathcal E:=\Ethreed_h(y)$, so that $h\mathcal E$ is the integral of the energy density over $B_1\times I_h$. It suffices to show that there is $h_0\in(0,1]$, depending only on $\Gamma$, such that the bound holds for $h\in(0,h_0]$. Indeed, for $h\in(h_0,1]$ the restriction of $y$ to $B_1\times I_{h_0}$ belongs to $\mathcal A^{\rm 3d}_{h_0}$, and $\Ethreed_h(y)\ge\frac{h_0}h\Ethreed_{h_0}(y|_{B_1\times I_{h_0}})\ge c\,h_0^3\log\frac1{h_0}\ge (c\,h_0^3\log\frac1{h_0})\,h^2\log\frac1h$.

Extend $y$ by $y_c$ to $(\R^2\setminus B_1)\times I_h$. Since the traces on $\partial B_1\times I_h$ agree, the extension, still denoted by $y$, belongs to $W^{1,2}_\mathrm{loc}(\R^2\times I_h;\R^3)$. On $(\R^2\setminus B_1)\times I_h$ it obeys $\dist^2(\nabla y,SO(3))\le Ch^2$, since $(Du_c,\nu_c)\in SO(3)$ and $|D\nu_c|\le C$ there.

\proofstep{Step 1: the plate map.} Let $\bar y(x'):=\frac1h\int_{I_h}y(x',x_3)\,\dd x_3$, so that $\bar y\in W^{1,2}_\mathrm{loc}(\R^2;\R^3)$, the in-plane gradient $\nabla'\bar y$ is the average of the in-plane gradient $\nabla'y$ over $I_h$, and $\bar y=u_c$ on $\R^2\setminus B_1$, because $\int_{I_h}x_3\,\dd x_3=0$. Let $\uR\in C^2(\R^2;\R^3)$ with $\uR=u_c$ on $\{|x'|\ge\frac12\}$ (for instance the competitor of Proposition~\ref{prop:upper} with $h=1$), let $\omega\in C^\infty_c(B_{1/4})$ be a standard mollifier as in Section~\ref{sec:tools}, $\omega^{(h)}(x'):=h^{-2}\omega (x'/h)$, which is supported in $B_{h/4}$, and
\begin{equation*}
 u:=\uR+\omega^{(h)}*(\bar y-\uR).
\end{equation*}
Then $u\in C^2(\R^2;\R^3)$, from $\bar y-\uR=0$ outside $B_1$
one obtains $u=\uR=u_c$ outside $B_{1+h/4}$.

\proofstep{Step 2: a pointwise estimate.} For $p\in \R^2$
let $Q_p:=(p+(-\frac h2,\frac h2)^2)\times I_h$, a cube of side $h$, and $e(p):=\int_{Q_p}\dist^2(\nabla y,SO(3))\dx$. By the rigidity estimate
\cite[Theorem 3.1]{FJM02}, whose constant is the same for all cubes by scaling, there is $R_p\in SO(3)$ with $\int_{Q_p}|\nabla y-R_p|^2\dx\le Ce(p)$. Let $R_p'\in O(2,3)$ be its first two columns. Since $\int \omega^{(h)}\dx'=1$ and $\int\nabla \omega^{(h)}\dx'=0$,
\begin{align*}
 Du(p)&=R_p'+\int_{\R^2} \omega^{(h)}(p-x')\big(\nabla'\bar y(x')-R_p'\big)\,\dd x'+\big(D\uR-\omega^{(h)}*D\uR\big)(p),\\
 D^2u(p)&=\int_{\R^2}\nabla \omega^{(h)}(p-x')\otimes\big(\nabla'\bar y(x')-R_p'\big)\,\dd x'+\big(D^2\uR-\omega^{(h)}*D^2\uR\big)(p).
\end{align*}
The last terms are bounded by $Ch$ and $C$, respectively. Using Cauchy--Schwarz, $\|\omega^{(h)}\|_2^2\le Ch^{-2}$, $\|\nabla \omega^{(h)}\|_2^2\le Ch^{-4}$, $B_{h/4}(p)\times I_h\subset Q_p$, and Jensen's inequality in $x_3$ we obtain
\begin{equation}\label{eq:3dpoint}
 \dist^2(Du(p),O(2,3))+h^2|D^2u(p)|^2\le Ch^{-3}\int_{Q_p}|\nabla y-R_p|^2\dx+Ch^2\le Ch^{-3}e(p)+Ch^2 .
\end{equation}

\proofstep{Step 3: integration.} Let $\lambda:=1+\frac h4$. For any $p\in B_\lambda$
one has $Q_p\subset B_{1+2h}\times I_h$.
Integrating, using Tonelli and the bound $\dist^2(\nabla y,SO(3))\le Ch^2$ outside $B_1\times I_h$,
\begin{equation*}
 \int_{B_\lambda}e(p)\,\dd p\le h^2\int_{B_{1+2h}\times I_h}\dist^2(\nabla y,SO(3))\dx\le h^2(h\mathcal E+Ch^4),
\end{equation*}
and \eqref{eq:3dpoint} yields
\begin{equation}\label{eq:3dto2d}
 \int_{B_\lambda}\dist^2(Du,O(2,3))+h^2|D^2u|^2\,\dd x'\le C(\mathcal E+h^2) .
\end{equation}

\proofstep{Step 4: conclusion.} Let $v(x'):=u(\lambda x')/\lambda$. Since $u_c$ is $1$-homogeneous and $u=u_c$ outside $B_\lambda$,
$v=u_c$ outside $B_1$, so $v\in\mathcal A_{\rm NL}$, and with $h':=h/\lambda$
\begin{equation*}
 \Eplate_{h'}(v)=\lambda^{-2}\int_{B_\lambda}\dist^2(Du,O(2,3))+h^2|D^2u|^2\,\dd x'\le C\mathcal E+Ch^2 .
\end{equation*}
By Theorem \ref{thm:nl}, $\Eplate_{h'}(v)\ge c\,h'^2\log\frac1{h'}\ge\frac c2h^2\log\frac1h$, hence $\mathcal E\ge c\,h^2\log\frac1h-Ch^2$, and the lower bound follows for $h\in(0,h_0]$ if $h_0$ is small.
\end{proof}

\section*{Acknowledgements}
We thank Ian Tobasco for inspiring discussions related to an earlier version of this work, and in particular for suggesting the problem of disks with holes discussed in Corollary~\ref{cor:annulus} 
and the reformulation of the main results via interpolation inequalities in Theorems~\ref{thm:interp} 
and \ref{thm:fvkinterp}..
This work was partially supported
by Deutsche Forschungsgemeinschaft (DFG) through project CRC~1720 -- 539309657
and project SPP~2256 -- 523956128.
The authors acknowledge Anthropic’s Claude for Scientists program, which provided reduced-cost access to Claude Code used in this research.
We thank the Erwin Schrödinger Institute in Vienna, where part of this work was carried out and presented during the meeting ``Microstructures in Materials'' in November 2026, for its hospitality.

\section*{Statement on the use of artificial intelligence}
During the preparation of this work the authors used the large language models Claude
Opus 5.5 and Fable 5.2 (Anthropic), accessed through the agentic coding tool Claude Code. The models were used
(i) to assist in the development of the proofs
and in drafting and revising the text of the manuscript; and 
(ii) to write the Lean~4 formalization \cite{LeanCode} of the results listed in Section~\ref{sec:lean}, which was produced entirely by the models, with guidance from the authors on
the statements and the proof strategy.
The authors have checked all mathematical arguments
in the paper and the formal statements in the Lean code (files \texttt{ClampedCone/\allowbreak Statement.lean} and \texttt{ClampedCone/\allowbreak StatementSmooth.lean}).
The proofs have been verified by the Lean proof checker. The authors reviewed and edited all content
produced with the assistance of the models and take full responsibility for the content of this article.

\printbibliography

\end{document}